\documentclass[a4paper]{amsart}
\usepackage{amsmath, amsfonts,amsthm,amssymb,amscd, verbatim,graphicx,color,xcolor, multirow,booktabs, caption, bm,chngcntr,adjustbox,longtable,mathtools,microtype, xfrac}
\usepackage{orcidlink, marvosym}
\definecolor{LinkBlueSlate}{HTML}{3E5F76}
\usepackage{tikz}
\usetikzlibrary{arrows.meta,positioning}
\usepackage[top = 78pt, bottom = 72pt, inner=108pt, outer=108pt]{geometry}
\usepackage{hyperref}
\usepackage[dvipsnames, table]{xcolor}
\hypersetup{colorlinks=true, linkcolor=Maroon, citecolor=OliveGreen, urlcolor=LinkBlueSlate}

\usepackage[capitalise,noabbrev]{cleveref}
\usepackage[shortlabels]{enumitem}

\newcommand{\Z}{\mathbb Z}

\newcommand{\N}{\mathbb N}
\newcommand{\ve}{\textsf v}
\newcommand{\Ta}{\mathcal T}
\newcommand{\gen}[1]{\left\langle #1\right\rangle}
\newcommand{\dom}{\operatorname{Dom}}
\newcommand{\im}{\operatorname{Im}}
\newcommand{\Sym}{\operatorname{Sym}}
\newcommand{\Ma}{\mathcal M}
\newcommand{\Dom}{\operatorname{Dom}}
\newcommand{\Mat}{\operatorname{Mat}}

\newtheorem{thm}{Theorem}[]
\newtheorem{lemma}[thm]{Lemma}

\newtheorem{proposition}[thm]{Proposition}
	
\newtheorem{thmx}{Theorem}[]

\theoremstyle{definition}

\newtheorem{remark}[thm]{Remark}
\newtheorem{construction}[thm]{Construction}
\newtheorem{example}[thm]{Example}
\newtheorem{question}[thm]{Question}

\author[M.~Barbieri]{Marco Barbieri \orcidlink{0000-0002-1638-5254}}
\address{Department of Mathematical Sciences, Durham University, DH1 3LE Durham, UK} 
\email{marco.barbieri@durham.ac.uk}

\author[A.~Zozaya]{Andoni Zozaya \orcidlink{0000-0002-5342-4814}} 
\address{Department of Statistics, Computer Science and Mathematics, Public University of Navarra (UPNA) \& Institute for Advanced Materials and Mathematics (INAMAT$^2$), \linebreak Arrosadia Campus, 31006 Pamplona, Spain}
\email{andoni.zozaya@unavarra.es}


\title{Lack of $3/2$-generation in Camm's amalgams}

\thanks{\textit{Funding.}
The research presented in this paper was carried out during a research visit by AZ to Durham University, funded by the Institute for Advanced Materials and Mathematics, INAMAT$^2$.
}

\begin{document}

\begin{abstract}
Adapting Camm's construction of $2$-generated infinite simple groups, we construct uncountably many pairwise nonisomorphic infinite simple $2$-generated groups that are not $3/2$-generated.
\end{abstract}

\maketitle

\tableofcontents

\section{Introduction}

\subsection{Background}

A group $G$ is \emph{$3/2$-generated} if every nonidentity element belongs to a generating pair, that is, for every $g\in G \setminus \{1\}$, there is an $h\in G$ such that $G=\gen{g,h}$.

All finite simple groups enjoy this property, as proved by Guralnick and Kantor in~\cite{GuralnickKantor2000}, and independently by Stein in \cite{Stein}, both using the Classification of Finite Simple Groups. Moreover, Breuer, Guralnick and Kantor in~\cite{BreuerGuralnickKantor2008} conjectured that a finite group is $3/2$-generated if and only if every proper quotient is cyclic. This was proved by Burness, Guralnick and Harper in~\cite{BurnessGuralnickHarper2021}. 

Donoven and Harper asked whether the finite-group characterization extends to $2$-generated infinite groups. (Observe that the assumption of $2$-generation is crucial: there are infinite simple groups that are not
$2$-generated, even among finitely generated groups -- see~\cite{Guba1986}.)
\begin{question}[\cite{DonovenHarper2020}, Question~1]
\label{quest:1}
Is there a $2$-generated infinite group with no noncyclic proper quotients that is not $3/2$-generated?
\end{question}

Cox answered Question~\ref{quest:1} affirmatively in \cite[Theorem~4.1]{Cox}. Let $\operatorname{Alt}(\mathbb Z)$ be the group of finitary even permutations of $\mathbb Z$, and let $t$ be the translation $n\mapsto n+1$. For every integer $k\geq 3$, the group
\[ G_k=\gen{\operatorname{Alt}(\mathbb Z),  t^k} \]
is $2$-generated, every proper quotient of $G_k$ is cyclic, but $G_k$ is not $3/2$-generated. Indeed, the $3$-cycle $(123)$ belongs to no generating pair of $G_k$. Nevertheless, these examples are not simple: $\operatorname{Alt}(\mathbb Z)$ is a proper normal subgroup with factor group is $G_k / \operatorname{Alt}(\mathbb Z) = \mathbb Z$.

This leaves open a sharper question, also posed by Harper.
\begin{question}[\cite{HarperSurvey}, Question~3.2]
\label{quest:2}
    Can a $2$-generated infinite simple group fail to be $3/2$-generated?
\end{question}

Although $3/2$-generation has been established for several families of $2$-generated infinite simple groups (see, for example, \cite{BDHH,Thompson,DonovenHarper2020,Polak23,HarperSurvey}), we answer Question~\ref{quest:2} affirmatively.
\begin{thmx}\label{thm:main}
There exist uncountably many infinite simple $2$-generated groups which are not $3/2$-generated.
\end{thmx}

\begin{remark}
    Analogues of $3/2$-generation are widespread among simple algebraic structures. For instance, every nonscalar element of the simple associative algebra $\Mat_n(\mathbf{F})$ belongs to a generating pair, regardless of the underlying field $\mathbf{F}$~\cite{Laffey}. Similarly, classical simple Lie algebras over algebraically closed fields of characteristic $0$ or $p\geq 5$ are $3/2$-generated~\cite{Bois1}. However, the general picture for simple Lie algebras is more subtle. Bois showed that several families of simple Lie algebras of Cartan type fail to be $3/2$-generated in any field of positive characteristic~\cite{Bois2}. Even more strikingly, in characteristics $2$ and $3$, there exist classical simple Lie algebras that are not even $2$-generated~\cite{CJZ25}.
    \end{remark}

\subsection{Construction} \label{sec:construction}
The crucial observation behind our construction is a geometric obstruction to $3/2$-generation, arising from the work of Kapovich and Weidmann~\cite{KapovichWeidmann1999}. Following \cite{automata}, a subgroup $H\leq G$ is \emph{pure in $G$} (or \emph{closed under radicals}) if, for every $g\in G$ and for every nonzero integer $n$, $g^n\in H$ implies $g\in H$. Suppose that $G$ is the fundamental group of a tree of groups with nontrivial edge groups, and that a vertex group $H$ is a pure subgroup of $G$ of infinite index. If $a\in H$ is an element of infinite order and $\langle a\rangle$ acts freely on the edges incident to the vertex corresponding to $H$ in the Bass--Serre tree, then $a$ does not belong to any generating pair of $G$. This fact is established, in our setting, in Proposition~\ref{prop:no-mate}. The difficulty is therefore to realise this geometric configuration within a $2$-generated simple group.

Our candidates come from the construction of uncountably many $2$-generated simple groups by Camm~\cite{Camm1953}. Recently, they have been revisited by Casals-Ruiz, Garreta, Kazachkov and de la Nuez Gonz\'alez in their work on simple groups sharing the same positive theory of free groups~\cite{CasalsGarretaKazachkovNuez}, disproving the Ore Conjecture (which is known for finite simple groups by~\cite{Ore}) for infinite simple groups. These groups are fundamental groups of graphs of groups with two vertices and one edge. The vertex groups are $A=F(a,p)$ and $B=F(b,q)$,  both free groups of rank $2$. The edge group is embedded in $A$ and $B$, respectively, as subgroups $U$ and $V$ of countably infinite rank. We specify these embeddings using three permutations $\rho,  \tau, \sigma \in \Sym(\mathbb Z)$ fixing $0$ so that
\begin{gather*}
    U = \gen{ a^i p^{\rho(i)} \mid i\in \mathbb Z} ,\\
    V = \gen{ b^i q^{\sigma(i)} \mid i \in\mathbb Z} ,\\
    \phi \colon U \to V, \quad a^i p^{\rho(i)} \mapsto b^{\tau(i)} q^{\sigma\tau(i)} .
\end{gather*}
The resulting amalgam is
\begin{equation*}
    G = A*_\phi B = \gen{ a, b, p, q \mid a^i p^{\rho(i)} = b^{\tau(i)} q^{\sigma\tau(i)},  i\in\mathbb Z } .
\end{equation*}

Since the powers of $a$ form a right transversal for $U$ in $A$ (see Lemma~\ref{lem:camm-transversals}~$(a)$), the subgroup $\langle a\rangle$ acts freely on the edges incident to the vertex corresponding to $A$ in the Bass--Serre tree. Moreover, if $U$ and $V$ are pure in $A$ and $B$, respectively, then $A$ is pure in $G$ (see Lemma~\ref{cor:Apure}).
Therefore, the geometric obstruction described above reduces our problem to constructing Camm's amalgams with pure edge group embeddings.

Following Camm's original strategy, we construct $\rho,\tau, \sigma$ as unions of increasing sequences of finite partial injections $\rho_s,  \tau_s,   \sigma_s$. At every stage, we extend these maps without changing previously assigned values. In Section~\ref{sec:2}, we give initial assignments that ensure $2$-generation and perfectness of $G$ (see Proposition~\ref{prop:two-generation} and Remark~\ref{prop:perfect}), while subsequent assignments, defined in Section~\ref{sec:41}, guarantee its simplicity (see Proposition~\ref{prop:simple}). Our novel requirement, and the main difficulty of the argument, lies in reconciling these assignments with the purity of the edge group embeddings.

At stage $s$, we define
\[
    U_s = \gen{ a^i p^{\rho_s(i)} \mid i \in \dom(\rho_s) } ,
    \quad \hbox{and} \quad
    V_s = \gen{ b^j q^{\sigma_s(j)} \mid j \in \dom(\sigma_s) } .
\]
We build $\rho_s$ and $\sigma_s$ so that $U_s$ is pure in $A$ and $V_s$ is pure in $B$ at every stage.
We observe that
\[
    U = \bigcup_{s\ge 0} U_s,
    \quad \hbox{and} \quad
    V = \bigcup_{s\ge 0} V_s ,
\]
and, since purity is preserved under ascending unions, this suffices to ensure the purity of $U$ and $V$ in $A$ and $B$, respectively.

In view of~\cite[Theorem~3.1]{automata}, purity of subgroups can be characterised in terms of their Stallings automata: no word induces a periodic orbit of length greater than one on the vertices. In Section~\ref{sec:purity}, we check this condition for the initial subgroups $U_0$ and $V_0$ (see Lemmas~\ref{lem:pure finite} and~\ref{lem: pure V}). We use this geometric criterion to develop a method for extending partial injections while preserving the purity of the corresponding subgroups (see Lemmas~\ref{lem:private} and~\ref{lem:cascade}).

In Section~\ref{sec:recursion}, we incorporate these tools into an explicit recursive algorithm. This is the technical crux of the algebraic argument. Besides ensuring $2$-generation and simplicity without compromising purity, we retain enough freedom to construct uncountably many pairwise nonisomorphic groups (see Proposition~\ref{prop:continuum}). The proof of simplicity is carried out in Section~\ref{sec:simplicity}, and it essentially follows the strategy of Camm’s manuscript. Finally, in Section~\ref{sec:witness}, we establish the aforementioned geometric obstruction, thus proving that $a$ does not belong to any generating pair of $G$ (see Proposition~\ref{prop:no-mate}), and Theorem~\ref{thm:main} thereof.

\subsection{AI disclosure}
We used ChatGPT 6 to help us in the onerous bookkeeping needed in \cref{sec:recursion} and to proof-read the paper.


\section{Initial assignment}
\label{sec:2}
Our starting point is to impose the following initial conditions\footnote{On $\rho$ and $\tau$, we retain the same initial conditions as in \cite[Condition~(I)]{Camm1953}, but we modify those on $\sigma$, because
$V=\gen{bq,b^2q^3,b^3q^4,b^4q^2}$ is not pure in $F(b,  q)$ (see Lemma~\ref{lem: pure V} later). Indeed, $x=b^3qb^{-1}\notin V$, whereas $x^2=(b^3q^4)(b^2q^3)^{-1}(b^4q^2)(bq)^{-1}\in V$.}
\begin{equation}\label{eq:seed}
\begin{alignedat}{5}
\rho_0(0)&=0,\quad &\rho_0(1)&=1,\quad &\rho_0(2)&=2,\quad &\rho_0(3)&=3,\quad &\rho_0(4)&=5,\\
\sigma_0(0)&=0,\quad &\sigma_0(1)&=1,\quad &\sigma_0(2)&=3,\quad &\sigma_0(3)&=5,\quad &\sigma_0(4)&=7,\\
\tau_0(0)&=0,\quad &\tau_0(1)&=1,\quad &\tau_0(2)&=2,\quad &\tau_0(3)&=4,\quad &\tau_0(4)&=3.
\end{alignedat}
\end{equation}
Hence, $G$ satisfies the relations
\begin{equation}\label{eq:relations}
 ap=bq,\quad a^2p^2=b^2q^3, \quad
 a^3p^3=b^4q^7,\quad a^4p^5=b^3q^5.
\end{equation}

We extract two consequences from these relations.

\begin{proposition}\label{prop:two-generation}
Suppose that the amalgamated product $G = A *_\phi B$ satisfies the relations in~\eqref{eq:relations}. Then $G$ is $2$-generated,
\[ G = \gen{ ap,  b^{-1}a } .\] 
\end{proposition}
\begin{proof}
    We denote $x = ap$ and $y= b^{-1}a$. Observe that the first and second relations give
    \[ byxp = a^2 p^2 = b^2 q^3 = bx q^2  \]
    and so $yxp=xq^2$. Since $p=y^{-1}q$,
    \[ q = x^{-1}yxy^{-1} \in \langle x, y \rangle  . \]
    Hence, $b = xq^{-1}$, $a = by$ and $p= a^{-1}x$ are also contained in $\langle x, y \rangle$.
\end{proof}

The same initial hypotheses readily imply that the groups in question are perfect, {\it i.e.}, $G = G'$. They thus provide further examples of groups that are not \(3/2\)-generated yet admit no nontrivial cyclic quotients,  without having to establish their simplicity as in Section~\ref{sec:simplicity}.

\begin{remark} \label{prop:perfect}
We observe that any group $G = A *_\phi B$ satisfying the relations in~\eqref{eq:relations} is perfect. Indeed, since the quotient of a perfect group is perfect, it is enough proving that 
\[ G_0 = \langle a, p ,b, q \mid  ap=bq, a^2p^2=b^2q^3, a^3p^3=b^4q^7, a^4p^5=b^3q^5 \rangle  \]
is perfect. Observe that
\[ G_{0}^{\rm ab} = \Z^4 / \operatorname{Row}(M) \Z^4 \]
for the exponent-sum matrix
\[ M= \begin{pmatrix}
1 & 1 & -1 & -1\\
2 & 2 & -2 & -3\\
3 & 3 & -4 & -7\\
4 & 5 & -3 & -5
\end{pmatrix} . \]
As $|\det(M)|=1$, $G_0^{\rm ab}$ is trivial, and thus $G$ is perfect. 
\end{remark}


\section{Purity}\label{sec:purity}
Let $D\subseteq\Z$ be a finite subset containing zero, and let $\theta\colon D\rightarrow\Z$ be an injective map such that $\theta(0)=0$. Define
$$
H(\theta)=\left\langle a^ip^{\theta(i)}\mid i\in D\right\rangle
\leq A = F(a,  p)  .$$
The purity of these subgroups can be studied by means of their Stallings graphs. (See \cite[Chapter 3]{DelgadoVentura} for the general theory of these graphs.) We briefly describe the features that will be needed in the following. The folded Stallings graph $\Gamma$  of the subgroup $H(\theta)$ consists of an $a$-labelled line and an $p$-labelled line, with vertices indexed by $i \in [\min{D},  \max{D}]$ in the former, and by $j \in [\min \theta(D), \max \theta(D)]$ in the latter. These vertices $\ve_i$ with $a$-coordinate $i$ and $p$-coordinate $\theta(i)$ are identified -- there are no further identifications. In particular, the graph has
\[
 |\textsf{V} \Gamma|
 =(\max D-\min D)
  +\bigl(\max\theta(D)-\min\theta(D)\bigr)+2-|D|
\]
vertices. Those lines are orientated such that reading the letter $a$ along the $a$-line increases the $a$-coordinate, and reading $p$ in the $p$-line decreases the $p$-coordinate. Moreover, every edge has an oppositely orientated inverse edge with the opposite orientation and inverse label. In particular, $a^ip^{\theta(i)}$ labels a loop at the base vertex $\ve_0$. 

For every vertex $\ve \in \Gamma$ and every word $w$ in the free monoid $\left\{a^{\pm 1},  p^{\pm 1} \right\}^{*}$, there is at most one walk in $\Gamma$ labelled $w$ starting from $\ve$. We denote its final vertex by $\ve w$ in case it exists (and, otherwise, the path is not defined). Hence, we obtain a partial map
$$\delta \colon \mathsf{V}\Gamma \times A \rightharpoonup \mathsf{V}\Gamma, \qquad (\ve, w) \mapsto \ve w  , $$
whose restriction to a fixed word $w$ defines a partial transformation  $\delta_w \colon \mathsf{V}\Gamma \rightharpoonup \mathsf{V}\Gamma$. The \emph{transition monoid} of $\Gamma$ is
$$\Ma(\Gamma)= \left\{ \delta_w \mid w \in \left\{a^{\pm 1},  p^{\pm 1} \right\}^{*}  \right\}  ,$$
 or, equivalently, the submonoid of $\mathsf{V}\Gamma^{\subseteq \mathsf{V}\Gamma}$ generated by the four partial maps $\delta_a, \delta_{a^{-1}}, \delta_p$ and $\delta_{p^{-1}}$.  We denote by $\Ma_\theta$ the transition monoid corresponding to the Stallings graph of $H(\theta)$.

 We say that $\Ma(\Gamma)$ is \emph{aperiodic} if none of its elements has a periodic orbit of length greater than one. This characterises when $H(\theta)$ is pure.

\begin{thm}[\cite{automata}, Theorem 3.1]
\label{lem:aperiodic}
The subgroup $H(\theta)$ is pure in $A$ if and only if
$\Ma_\theta$ is aperiodic.
\end{thm}

We first use this criterion to show that the subgroups arising from the initial conditions \eqref{eq:seed} are pure in the free group of rank two.

\begin{lemma}\label{lem:order}
Let $(D, \prec)$ be a totally ordered set, and let $f \colon D \rightharpoonup D$ be an order-preserving partial transformation. If $f^m(i)=i$ for some $i \in D$ and $m \geq 1$, then $f(i)=i$. \end{lemma}
\begin{proof} If \(i \prec f(i)\), since $f$ is an order-preserving transformation
\[i \prec f(i) \prec f^2(i)
\prec \cdots \prec f^n(i)= i  ,\]
which yields $f(i)=i$. If \(f(i) \prec i\), identically we also get that $f(i)=i$. 
\end{proof}

\begin{lemma}
\label{lem:pure finite}
Let $F(a,  p)$ be the free group of rank $2$. The subgroup
$$
U_0=\gen{ap,a^2p^2,a^3p^3,a^4p^5}
$$
is pure in $F(a,  p)$.
\end{lemma}

\begin{proof}
We note that $U_0$ has the form $H(\rho_0)$ for the map
$\rho_0 \colon D= \{0,1,2,3,4\} \rightarrow \Z$ defined by
$$
0\mapsto0,\quad
1\mapsto1,\quad
2\mapsto2,\quad
3\mapsto3,\quad
4\mapsto5  .
$$
We denote the Stallings graph of $U_0$ by $\Gamma$.

\begin{figure}[ht]
\centering
\begin{tikzpicture}[
    >=Stealth,
    vertex/.style={
        circle,
        draw,
        minimum size=7mm,
        inner sep=1pt
    },
    aedge/.style={->,thick},
    pedge/.style={->,thick,densely dashed}
]
  \node[vertex] (v0) at (0,0) {$0$};
  \node[vertex] (v1) at (1.8,0) {$1$};
  \node[vertex] (v2) at (3.6,0) {$2$};
  \node[vertex] (v3) at (5.4,0) {$3$};
  \node[vertex] (v4) at (7.3,0.9) {$4$};
  \node[vertex] (v5) at (7.3,-0.9) {$5$};

  \draw[->] (-0.8,0) -- (v0);

  \draw[aedge] (v0) -- node[above] {$a$} (v1);
  \draw[aedge] (v1) -- node[above] {$a$} (v2);
  \draw[aedge] (v2) -- node[above] {$a$} (v3);
  \draw[aedge] (v3) -- node[above,sloped] {$a$} (v4);

  \draw[pedge] (v1) to[bend left=28]
       node[below] {$p$} (v0);
  \draw[pedge] (v2) to[bend left=28]
       node[below] {$p$} (v1);
  \draw[pedge] (v3) to[bend left=28]
       node[below] {$p$} (v2);
  \draw[pedge] (v4) --
       node[right] {$p$} (v5);
  \draw[pedge] (v5) --
       node[below,sloped] {$p$} (v3);
\end{tikzpicture}
\caption{The folded Stallings graph of $U_0$. Solid arrows represent positive $a$-transitions and dashed arrows positive $p$-transitions. Every displayed edge has an inverse edge with the inverse label. Not to clutter the picture, these inverse edges are left implicit.}
\label{fig:U4-stallings}
\end{figure}
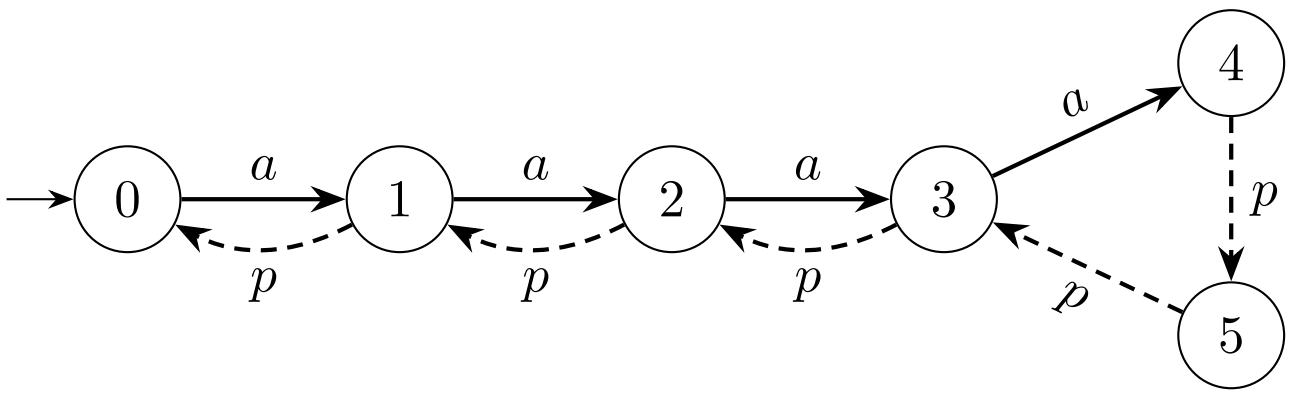

As in the figure above, denote the vertex set of $\Gamma$ by
\[\mathsf{V}\Gamma = \{0,1,2,3,4,5\}  .\]
Note that \(\delta_a\) is given by
\[
0\mapsto1,\quad
1\mapsto2,\quad
2\mapsto3,\quad
3\mapsto4  ,
\]
whereas \(\delta_p\) is given by
\[
1\mapsto0,\quad
2\mapsto1,\quad
3\mapsto2,\quad
5\mapsto3,\quad
4\mapsto5  . \]
The partial transformations \(\delta_{a^{-1}}\) and \(\delta_{p^{-1}}\) are the inverses of \(\delta_a\) and \(\delta_p\), respectively.
If we equip the finite set $\mathsf{V}\Gamma$ with the total order
\[
0\prec1\prec2\prec3\prec5\prec4  ,
\]
then both \(\delta_a\) and \(\delta_p\) are order-preserving. Since the inverse of an order-preserving partial injection is again order-preserving, so are \(\delta_{a^{-1}}\) and \(\delta_{p^{-1}}\).
Hence, any partial transformation $\delta_w$ is order-preserving, and therefore, by Lemma~\ref{lem:order}, there is no periodic orbit of length greater than one in $\Gamma$.  The result now follows from Theorem \ref{lem:aperiodic}.
\end{proof}

A verbatim proof works for $V_0$.

\begin{lemma}\label{lem: pure V}
Let $F(b,  q)$ be the free group of rank $2$. The subgroup
$$ V_0=\langle bq,  b^2q^3,  b^3q^5,  b^4q^7\rangle $$
is pure in $F(b,  q)$.
\end{lemma}
\begin{proof}
Consider the total order $0 \prec 1 \prec 5 \prec 2 \prec 6 \prec 3 \prec 7 \prec 4$ in the vertices of the Stallings graph of $V_0$ numbered as displayed.

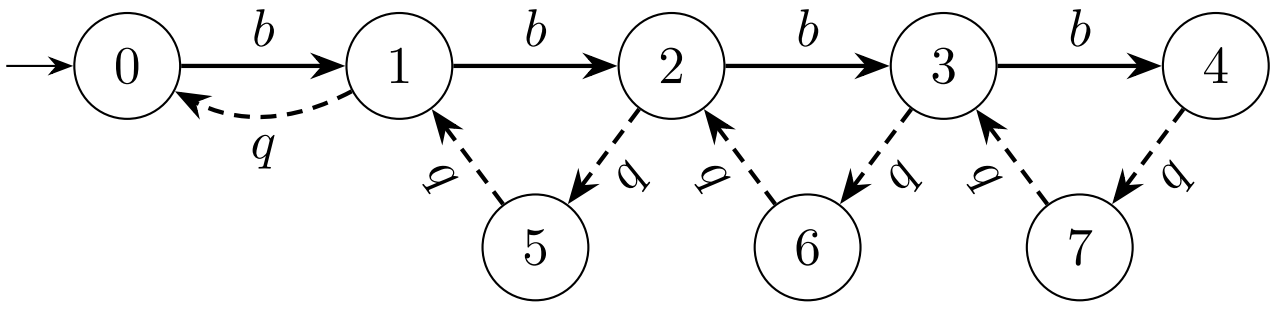
\begin{figure}[ht]
\centering
\begin{tikzpicture}[
    >=Stealth,
    vertex/.style={
        circle,
        draw,
        minimum size=7mm,
        inner sep=1pt
    },
    bedge/.style={->,thick},
    qedge/.style={->,thick,densely dashed}
]
  \node[vertex] (v0) at (0,0) {$0$};
  \node[vertex] (v1) at (1.8,0) {$1$};
  \node[vertex] (v2) at (3.6,0) {$2$};
  \node[vertex] (v3) at (5.4,0) {$3$};
  \node[vertex] (v4) at (7.2,0) {$4$};

  \node[vertex] (v5) at (2.7,-1.2) {$5$};
  \node[vertex] (v6) at (4.5,-1.2) {$6$};
  \node[vertex] (v7) at (6.3,-1.2) {$7$};

  \draw[->] (-0.8,0) -- (v0);

  \draw[bedge] (v0) -- node[above] {$b$} (v1);
  \draw[bedge] (v1) -- node[above] {$b$} (v2);
  \draw[bedge] (v2) -- node[above] {$b$} (v3);
  \draw[bedge] (v3) -- node[above] {$b$} (v4);

  \draw[qedge] (v1) to[bend left=28]
       node[below] {$q$} (v0);

  \draw[qedge] (v2) -- node[below,sloped] {$q$} (v5);
  \draw[qedge] (v5) -- node[below,sloped] {$q$} (v1);

  \draw[qedge] (v3) -- node[below,sloped] {$q$} (v6);
  \draw[qedge] (v6) -- node[below,sloped] {$q$} (v2);

  \draw[qedge] (v4) -- node[below,sloped] {$q$} (v7);
  \draw[qedge] (v7) -- node[below,sloped] {$q$} (v3);
\end{tikzpicture}
\caption{The folded Stallings graph of $V_0$. Solid arrows represent positive $b$-transitions and dashed arrows positive $q$-transitions. }
\label{fig:V0-stallings}
\end{figure}
We can conclude by the same reasoning as in Lemma~\ref{lem:pure finite}.
\end{proof}

For the remainder of this section, we draw on the Stallings graph criterion to present two ways for extending partial transformations to a larger domain whilst retaining the purity of the associated subgroups. We begin with a normal form reduction lemma.

\begin{lemma}\label{lem:reduced-cycle}
Let $w$ be a word that induces a cycle of length $n>1$ in the Stallings graph $\Gamma$ of some $H(\theta)$. Then there is a cyclically reduced word
\[\hat{w}=p^{k_1}a^{\ell_1}\cdots p^{k_r}a^{ \ell_r}  , \]
for some $k_j,\ell_j \in \Z \setminus \{0\}$ which induces a cycle of the same length.
\end{lemma}

\begin{proof}
Suppose that $w$ gives a cycle
\[ \mathsf{v}_0 \xrightarrow{\;w\;} \mathsf{v}_1 \xrightarrow{\;w\;} \dots \xrightarrow{\;w\;} \mathsf{v}_{m-1} \xrightarrow{\;w\;} \mathsf{v}_0  ,
\]
where the vertices $\mathsf{v}_0, \dots, \mathsf{v}_{m-1}$ are all distinct.

Deleting a subword $xx^{-1}$ from $w$, where $x \in \{ a^{\pm 1}, p^{\pm 1}\}$, removes a backtracking subpath without changing its endpoints, and thus the freely reduced form of $w$ induces the same cycle. In particular, we can consider a reduced expression for $w$. Moreover, since a nonzero power of $a$ (and of $p$) induces a nonbacktracking path on the $a$-line (and on the $p$-line, respectively), $w$ involves both generators. 

Observe that we may cyclically rotate $w$. Indeed, if $w=uv$, for every $i\in \{0, \dots, m-1\}$ we set $\mathsf{v}_i' = \delta_u(\mathsf{v}_i)$, such that

\[ \mathsf{v}_i \xrightarrow{\;u\;} \mathsf{v}_i'
\xrightarrow{\;v\;} \mathsf{v}_{i+1} \xrightarrow{\;u\;} \mathsf{v}_{i+1}' .\]

Thus, $vu$ induces a cycle of the same length but on the vertices $\mathsf{v}_i'$. (Note that they are all distinct because $\delta_u$ is injective.) Therefore, after adequate cyclic rotations and letter cancellations, we obtain a word
$$ \hat{w}=s_1\cdots s_{2r}  ,
$$
where the $s_j$ are its nontrivial syllables, where consecutive syllables, including $s_{2r}$ and $s_1$, involve different generators, and that induces a cycle of length $m$ on $\Gamma$. After applying an extra cyclic rotation if necessary, we obtain a word of the prescribed form. 
\end{proof}

In view of the preceding lemma, we tacitly work with words in reduced form, and we write  $\delta_w$ for $w\in F(a,p)$, with this convention understood.

For the first extension, we need to define \emph{sumsets} and \emph{sets of differences} of subsets of integers. For $D_1,D_2\subseteq\Z$, let
$$ D_1+D_2 = \{n+m\mid n\in D_1,\ m\in D_2\} $$
and
$$ D_1-D_2 = \{n-m\mid n\in D_1,\ m\in D_2\}  . $$

\begin{lemma}\label{lem:private}
Let $\theta\colon D\rightarrow\Z$ be an injective map defined on the finite set $D \subseteq \Z$, and let $S = \theta(D)$. Let $d \notin D$ be an integer, let $n\in\Z$ be such that
$$
n\notin S,\qquad
n\notin S+(S-S),\qquad
2n\notin S+S  ,
$$
and let $\psi\colon D\cup\{d\}\rightarrow\Z$ be the extension of $\theta$ defined by $\psi(d)=n$ and $\psi(i)=\theta(i)$ whenever $i \in D$. If $H(\theta)$ is pure, then $H(\psi)$ is also pure.
\end{lemma}
\begin{proof}
We denote by $\Gamma_\theta$ and $\Gamma_\psi$  the Stallings graphs of $H(\theta)$ and $H(\psi)$, respectively. Since $H(\theta)$ is pure, by Theorem~\ref{lem:aperiodic}, the monoid $\Ma_\theta$ is aperiodic. We shall prove that $\Ma_{\psi}$ is also aperiodic.

We consider vertices of $\Gamma_\psi$ that lie both on the $a$-line and on the $p$-line. These are the vertices $\mathsf{v}_i \in \mathsf{V}\Gamma_\psi$ for $i \in D$, with respective $a$- and $p$-coordinates $i \in D$ and $\theta(i) \in S$, together with the additional vertex $\mathsf{v}_d \in \mathsf{V}\Gamma_\psi$, which has $a$-coordinate $d$ and $p$-coordinate $n$. Set $J = \{ \ve_i \in \textsf{V}\Gamma_\psi \mid i \in D \}$ and $J' = J \cup \{ \ve_d \}$.

We claim that, for every $s \in S$, there is a unique path labelled $p^{n-s}$ whose endpoints are in $J'$, and it is precisely the one starting at $\ve_d$. On the one hand, such a path exists, because, if $s=\theta(i)$, then 
\[ \mathsf{v}_d \; \xrightarrow{\;p^{n-s}\;} \; \mathsf{v}_i  .\]

On the other hand, since $n \notin S$, we have $n-s \neq 0$, and so the path is nontrivial. 
Aiming for a contradiction, suppose that there is another path 
\[ \mathsf{v}_x \; \xrightarrow{\;p^{n-s}\;} \; \mathsf{v}_y  ,\]
with $\mathsf{v}_x,  \ve_y \in J'$ and $\ve_x \neq \ve_d$. If $\ve_y \neq \ve_d $, then
\[ n-s = \psi(x) - \psi(y) = \theta(x) - \theta(y)  , \] 
and then
\[ n \in S + (S-S)  ,\]
contrary to the choice of $n$. If $\mathsf{v}_y = \mathsf{v}_d$, then 
$$2n = \theta(x) + s \in S+S  ,$$
again contrary to the choice of $n$. Our claim is thus proved.

In order to prove that $\Ma_\psi$ is aperiodic,  we suppose that there is a word $w \in A$ such that $\delta_w$ has a periodic orbit, say
$$ \ve_{i_1} \xrightarrow{\;w\;} \ve_{i_2} \xrightarrow{\;w\;} \dots \xrightarrow{\;w\;} \ve_{i_{m}} \xrightarrow{\;w\;} \ve_{i_1}  ,
$$
where $m>1$ and the vertices $\ve_{i_j}$ are all distinct. Moreover, using~\cref{lem:reduced-cycle}, we also assume that
\[ w = p^{k_1}a^{\ell_1} \dots p^{k_r} a^{\ell_r} = s_1 s_2 \dots s_{2 r}\]
where $s_{2l-1} = p^{k_l}$ and $s_{2l} = a^{\ell_l}$ are its nontrivial syllables.

For $j \in \{1, \dots, m \}$ and $l \in \{0, \dots, 2 r \}$, we define
\[ \ve_{i_j ,  l} = \delta_{s_1 \dots s_l}(\ve_{i_j}) .\]
Note that $\ve_{i_j,  0} = \ve_{i_j}$, $\ve_{i_j,  2r} = \ve_{i_{j+1}}$, and, that as $\ve_{i_j,  l}$ is in the domain of both $\delta_{s_{l+1}}$ and $\delta_{s_l}^{-1}$, then $\ve_{i_j,  l} \in J'$ for any $j, l$. 

We claim that, for some indices $j, l$, we must have $\ve_{i_j,  l} = \ve_d$. We assume not. Then all the vertices are actually in $J$. Each syllable path then joins two vertices in $\mathsf{V}\Gamma_\psi$ such that the path joining their counterparts in $\mathsf{V}\Gamma_\theta$ has the same label. Concatenating these paths in $\Gamma_\theta$ yields a nontrivial cycle in $\Ma_\theta$, contradicting its aperiodicity.

By taking the cyclic conjugate $s_{l+1}\dots s_{2r} s_1 \dots s_l$ of $w$, and by renumbering the cycle, we can assume that $\ve_{i_1}=\mathsf{v}_d$. Moreover, we can also assume that, after this rotation, the first syllable is $p^k=p^{n-s}$ for some $s \in S$ (for, if the first syllable is a power of $a$, we consider the cycle given by $w^{-1}$).
Hence, we have reduced to the case where 
\[ \ve_{i_1} = \mathsf{v}_d \quad \text{ and } \quad w = p^{n-s}s_2\dots s_{2r} \quad \text{ with } s \in S  .\]
For every $\ve_{i_j}$, the initial syllable $p^{n-s}$ gives a path 
\[ \ve_{i_j}  \xrightarrow{\;p^{n-s}\;}  \delta_{p^{n-s}}(\ve_{i_j}) = \ve_{i_j, 1}  \]
between two vertices of $J'$. Nevertheless, the uniqueness established above forces $\ve_{i_j} = \ve_d$ for all $j =2, \dots, m$, contradicting the fact that all the vertices of the orbit were distinct. Consequently, $\Ma_\psi$ is aperiodic, and the result follows from Theorem~\ref{lem:aperiodic}.
\end{proof}

Since there are only finitely many forbidden values for $n$ in the previous lemma, we can recursively construct purity-preserving extensions of $\theta$ that require adding a new point to the domain.

For the second result regarding purity preserving extensions of this section, we adapt the cascade-product construction for transformation semigroups (see \cite[Section~2]{EgriNagyMitchellNehaniv}). For that purpose, we consider partial transformations $\Z^2 \rightharpoonup \Z^2$ of the form
$$
(i,c)\longmapsto\bigl(\theta(i),  \alpha_i(c)\bigr),
$$
where $\theta \colon\Z\rightharpoonup\Z$ and, for each $i\in\operatorname{Dom}{\theta}$, there is a partial transformation $\alpha_i\colon\Z\rightharpoonup\Z$. In other words, the first coordinate is transformed independently, whereas the transformation
applied to the second coordinate might depend on the first.
The image of $(i,  c)$ is defined precisely when
$i\in\operatorname{Dom}(\theta)$ and
$c\in\operatorname{Dom}(\alpha_i)$. In our application, transitions on the first coordinate come from $\Ma(\Gamma_\theta)$, while on the second coordinate we will have order-preserving partial injections of $\Z$.

We will use the following elementary observation to ensure the uniqueness of the two-coordinate representations used below.

\begin{lemma}\label{lem:separation-scales}
Let $N,  M$ be positive integers with $M>4N$, and let $q,  q', r,  r' \in \Z$ with $|r|,  |r'| < 2N$.  Suppose that
$$
qM+r=q'M+r'.
$$
Then $q=q'$ and $r=r'$.
\end{lemma}

\begin{proof}
The integer $r'-r=(q-q')M $
is a multiple of $M$ with absolute value 
$|r'-r| \leq 2N + 2N= 4N<M$.
Therefore, $r'-r=0$, yielding both equalities.
\end{proof}

\begin{lemma}\label{lem:cascade}
Let $D \subseteq \Z$ be a finite set with $0 \in D$, let $\theta\colon D\rightarrow\Z$ be an injective map such that $\theta(0)=0$, and let $N,  M \in \N$ be two positive integers such that
$$ N>\max_{i\in D}\{|i|,|\theta(i)|\} $$
and $M>4N$. For each $i\in D$, let
$\pi_i\colon\Z\rightharpoonup\Z$ be an order-preserving partial injection with finite domain. Suppose that $H(\theta)$ is pure, that
$0\in\operatorname{Dom}(\pi_0)$, and that $\pi_i(0)=0$ whenever $0\in\operatorname{Dom}(\pi_i)$.
Define the set
$$ E=\{cM+i\mid i\in D,\ c\in\operatorname{Dom}(\pi_i)\} $$
and the map
$$ \psi\colon E\rightarrow\Z,
\quad cM+i\mapsto\pi_i(c)M+\theta(i) . $$
Then $\psi$ is injective, $\psi(0)=0$, and $H(\psi)$ is pure.
\end{lemma}
\begin{proof}
We first verify that $\psi$ is well-defined, injective and that $\psi(0)=0$. If $cM+i=dM+j$, with $i,j\in D$, then, since $|i|,|j|<N$, Lemma~\ref{lem:separation-scales} gives  $c=d$ and $i=j$. Hence, every element of $E$ has a unique representation of the prescribed form, and $\psi$ is well-defined.
To prove injectivity, we suppose that
$$
\pi_i(c)M+\theta(i)=\pi_j(d)M+\theta(j).
$$
Since $|\theta(i)|,  |\theta(j)|<N$, Lemma~\ref{lem:separation-scales} implies $\theta(i)=\theta(j)$ and $\pi_i(c)=\pi_j(d)$. The injectivity of $\theta$ implies that $i=j$, and that of $\pi_i$ then gives $c=d$.
Moreover, $0\in E$ and
$$
\psi(0)=\pi_0(0)M+\theta(0)=0 .
$$

Let $\Gamma_\theta$ and $\Gamma_\psi$ be the Stallings graphs of $H(\theta)$ and $H(\psi)$, respectively. For a word $w \in F(a,  p)$, write $\delta_w$ and $\delta'_w$ for the partial injections defined by reading $w$ in $\Gamma_\theta$ and $\Gamma_\psi$, respectively. Denote the $a$- and $p$-lines of $\Gamma_\theta$ by $\Gamma_\theta^{(a)}$ and $\Gamma_\theta^{(p)}$, respectively, and those of $\Gamma_\psi$ by $\Gamma_\psi^{(a)}$ and $\Gamma_\psi^{(p)}$. As in the proof of \cref{lem:private}, we consider
$$ J=\mathsf{V}\Gamma_\theta^{(a)}\cap\mathsf{V}\Gamma_\theta^{(p)},
\quad \hbox{and} \quad
J'=\mathsf{V}\Gamma_\psi^{(a)}\cap\mathsf{V}\Gamma_\psi^{(p)}.
$$
For each $i\in D$, let $\mathsf{v}_i \in J$ be the vertex with $a$-coordinate $i$ and $p$-coordinate $\theta(i)$. Similarly, we can label the vertices in $J'$ as
$$\left\{\ve_{(i,c)} \mid i\in D,\ c\in\operatorname{Dom}(\pi_i) \right\}  ,$$
where $\ve_{(i,c)}$ has $a$-coordinate $cM+i$ and $p$-coordinate $\psi(cM+ i)=\pi_i(c)M+\theta(i)$. 

We start by studying the effect of syllables of the form $a^k$ or $p^k$, with $k\ne0$, on the vertices in $J'$. First, suppose that there is a path
$$ \ve_{(i,c)} \xrightarrow{\;a^k\;} \ve_{(j,d)} $$
in $\Gamma_\psi$. Comparing the $a$-coordinates we get
$$k=(d-c)M+(j-i)  .$$
Since $|j-i|<2N$, Lemma~\ref{lem:separation-scales} implies that the integers $s_a(k) =d-c$ and $\kappa_a(k) = j-i$ are uniquely determined by $k$ (independently of the endpoints of the path). In particular, there is a path 
$$ \ve_i \xrightarrow{\;a^{\kappa_a(k)}\;} \ve_j $$
in $\Gamma_\theta$. Moreover, for a fixed $i$, in the second coordinate $a^{k}$ gives rise to the order-preserving partial injection $c \mapsto c + s_a(k)$ defined on the domain  
$$\left\{ c \in \Dom(\pi_i) \mid c+s_a(k) \in\operatorname{Dom}(\pi_j) \right\}  . $$
Similarly, for a syllabe of the form $p^k$, comparing $p$-coordinates we get
$$
k=\left(\pi_i(c)-\pi_j(d)\right)M
  +\left(\theta(i)-\theta(j)\right)  .$$
Since $|\theta(i)-\theta(j)|<2N$, the integers $s_p(k)=\pi_i(c)-\pi_j(d)$ and $\kappa_p(k)=\theta(i)-\theta(j)$ are uniquely determined by $k$. Hence, there is a path
$$ \ve_i\xrightarrow{\;p^{\kappa_p(k)}\;} \ve_j $$
in $\Gamma_\theta$; and  for a fixed $i$, the corresponding map on the second coordinate is
$$ c \mapsto\pi_j^{-1}\bigl(\pi_i(c)-s_p(k)\bigr),
$$
with domain
$$\left\{c\in\dom(\pi_i)
  \mid \pi_i(c)-s_p(k)\in\pi_j\left(\operatorname{Dom}(\pi_j) \right) \right\}  .$$
This is an order-preserving partial injection, because $\pi_i$, translations and $\pi_j^{-1}$ all preserve the order.

In order to prove the purity of $H(\psi)$, suppose that $(\delta'_w)^m \ve_{(i,  c)} = \ve_{(i,  c)}$ for some $m \geq 1$, giving rise to a the periodic orbit 
$$ \ve_{(i_1,  c_1)} \xrightarrow{\;w\;} \ve_{(i_2,  c_2)} \xrightarrow{\;w\;} \ldots \xrightarrow{\;w\;} \ve_{(i_{m},  c_{m})} \xrightarrow{\;w\;} \ve_{(i_1,  c_1)}    .
$$
On the one hand, in view of Lemma~\ref{lem:reduced-cycle}, we can assume that $w = p^{k_1} a^{\ell_2} \dots p^{k_r}a^{\ell_r} $, and then the word 
$$ \bar w =  p^{\kappa_p(k_1)} a^{\kappa_a(\ell_1)} \dots p^{\kappa_p(k_r)}a^{\kappa_a(\ell_r)} \in F(a,  p)$$
gives rise to a periodic orbit 
$$ \ve_{i_1} \xrightarrow{\;\bar{w}\;} \ve_{i_2} \xrightarrow{\;\bar{w}\;} \ldots \xrightarrow{\;\bar{w}\;} \ve_{i_{m}} \xrightarrow{\;\bar{w}\;} \ve_{i_1}    
$$
in $\Gamma_\theta$. In particular, $\delta_{\bar w}^m(\ve_{i_1})= \ve_{i_1}$. Moreover, by hypothesis $H(\theta)$ is pure, so by Theorem~\ref{lem:aperiodic}, \(\Ma_\theta\) is aperiodic, and thus $\delta_{\bar{w}}(\ve_{i_1}) = \ve_{i_1}$. That is, we get a periodic orbit 
$$ \ve_{(i,  c_1)} \xrightarrow{\;w\;} \ve_{(i,  c_2)} \xrightarrow{\;w\;} \ldots \xrightarrow{\;w\;} \ve_{(i,  c_{m})} \xrightarrow{\;w\;} \ve_{(i,  c_1)}  ,
$$
where all the vertices have the same first-coordinate, say $i$.

For a fixed $\ve_i \in \Dom (\delta_{\bar w})$, on the second coordinate we just apply repeatedly a fixed order-preserving partial transformation $\beta_i \colon \Dom (\pi_i) \rightharpoonup \operatorname{Dom} (\pi_{i})$. Hence, $\beta_i^m(c_1)=c_1$. By virtue of Lemma~\ref{lem:order}, we conclude that $\beta_i(c_1)=c_1$, and therefore $\delta'_w (\ve_{(i,  c_1)}) = \ve_{(i,  c_1)}$. Consequently,  $\Ma_\psi$ is aperiodic, and  Theorem~\ref{lem:aperiodic} gives the result.
 \end{proof}


\section{Recursive construction}\label{sec:recursion}
In this section, we construct the permutations $\rho$, $\sigma$ and $\tau$ that appear in Subsection~\ref{sec:construction} by recursively extending injective partial transformations of $\Z$ in a compatible way. To preserve the properties required to prove Theorem~\ref{thm:main}, we need to establish the veracity of six conditions, introduced below as \ref{cond:nesting}--\ref{cond:abwords}. In Section~\ref{sec:41}, we present how to algorithmically construct the transformations; in Section~\ref{sec:42}, we prove that the aforementioned conditions are satisfied; while in Section~\ref{sec:43}, we prove that the isomorphism classes of groups built according to these transformations are uncountably many.

Suppose that, at the $t$-th step, we are equipped with three injective partial transformations
\[\rho_t,  \tau_t,  \sigma_t  \colon \Z \rightharpoonup \Z ,\]
each of them mapping $0$ to itself. Observe that the set of all integers $i$ for which all three values $\rho_t(i)$, $ \tau_t(i)$ and $\sigma_t \tau_t(i)$ are defined at stage $t$ is\footnote{These are precisely the indices that appear in the defining relations of the group  $G_t$. Since all subsequent stages retain these values, such a relation remains valid through later stages and, in particular, in the final group $G$.}
\begin{equation}
    \label{eq:Js}
    J_{t} = \{ i \mid i \in \dom(\rho_{t}) \cap  \dom(\tau_{t}) \textup{ and } \tau_{t}(i) \in \dom(\sigma_{t}) \}  .
\end{equation}
We write $g_i = a^i p^{\rho_t(i)}$ whenever $i \in \dom(\rho_t)$, and $h_i=b^i q^{\sigma_t(i)}$ whenever $i \in \dom(\sigma_t)$. Using this notation, we define the sequences of groups 
\begin{gather*}
    U_t = \gen{g_i \mid  i \in \dom(\rho_t)} \leq A, \quad V_t = \gen{h_{i} \mid  i \in \dom(\sigma_t)} \leq B,\\
    G_t = \langle a,  b, p, q \mid  g_i=h_{\tau(i)}, \quad \forall i \in J_t \rangle .
\end{gather*}

Note that the final amalgamated product shall be nothing but the direct limit of the groups $G_t$ with $t \in \N_0$.

We define a partial ordering $\prec$ on the sets of injective partial transformation over $\Z$ so that $\alpha \prec \beta$ whether $\Dom (\alpha) \subseteq \Dom (\beta)$ and, for every $i \in \Dom(\alpha)$, $\alpha(i) = \beta(i)$. Moreover, in order to ensure that every integer eventually is both in the domain and in the image of the three final transformations, we consider the \emph{back-and-forth ordering} of the integers, that is,
\[ z_0=0, \quad z_1=1,\quad z_2=-1,\quad z_3=2,\quad z_4=-2,\quad\ldots  \]
We also equip the free group of countable rank  $F(x_i \mid i \in \N)$ with an arbitrary enumeration
\[ u_0=1, \quad u_1,\quad u_2,\quad u_3,\quad \ldots \]
of its words, and the free group of rank two $\langle a, b \rangle \leq A \ast_\phi B$ with an arbitrary enumeration
\[ w_0=1, \quad w_1, \quad w_2,\quad w_3,\quad\ldots  \]
of its elements.

Suppose, at stage $s-1$, that the triple $(\rho_{s-1},  \tau_{s-1},  \sigma_{s-1})$ of injective partial transformations satisfying the initial assignments \eqref{eq:seed} is defined. We construct a triple of injective partial transformations $(\rho_{s},  \tau_{s},  \sigma_{s})$ satisfying the following conditions, provided the initial triple of partial transformations does so. 

\begin{enumerate}[label=\textup{\color{Maroon}[C\arabic*]}]
\item\label{cond:nesting}
The extensions are compatible in the sense that
\[
 \rho_{s-1}\prec \rho_s,\qquad
 \tau_{s-1}\prec \tau_s,  \qquad
 \sigma_{s-1}\prec \sigma_s  . \]

\item\label{cond:backforth}
The integer $z_s$ belongs to the domain and image of the new transformations, that is, for every $k \leq s$,
\[
 z_k \in \dom(\rho_{s})\cap \im(\rho_{s}) \cap \dom(\tau_s)\cap \im(\tau_s)
 \cap \dom(\sigma_s)\cap \im(\sigma_s) . \]

\item\label{cond:purity}
The finitely generated subgroups
\begin{gather*}
    U_s= \langle a^ip^{\rho_s(i)} \mid i\in\dom(\rho_s) \rangle \leq A ,\\
    V_s= \langle b^iq^{\sigma_s(i)} \mid i \in\dom(\sigma_s) \rangle \leq B
\end{gather*}
are pure in their respective vertex groups. 

\item\label{cond:edgewords}

For every $1\leq t\leq s$, if the $t$-th element of the free group of countable rank $F(x_i \mid i \in \N)$ is 
\[ x_{i_{t,1}}^{\varepsilon_{t,1}} \cdots  x_{i_{t,r_t}}^{\varepsilon_{t,r_t}}  , \]
with $\varepsilon_{t,k}\in\{\pm1\}$, then all indexes $i_{t, 1}, \dots i_{t, r_t}$ belong to $J_s$. In particular, the element\footnote{By an abuse of notation, we use $u_s$ to denote both an element of the free group of countable rank and its image in $U$ under the evaluation $x_i \mapsto g_i$.} $u_t = g_{i_{t,1}}^{\varepsilon_{t,1}} \dots  g_{i_{t,r_t}}^{\varepsilon_{t,r_t}}$ can be realised in $G_s$. 

\item \label{cond: integer-M} There exists an integer $M_s \geq | 2s|$ such that the relation 
\begin{equation*} 
u_s^{-1}a^{-5M_s}b^{5M_s}u_s
 =
 a^{-(5+2r_s)M_s}b^{(5+2r_s)M_s} 
 \end{equation*}
holds in $G_s$. ({\it cf.} Camm's \cite[Equation~$(E)$]{Camm1953}.)

\item\label{cond:abwords}
For every $1\leq t\leq s$, if $w_t$ is not cyclically conjugate to a word of the type $a^n$ or $b^n$ for some $n \in \Z$, we fix a cyclically reduced conjugate $\bar w_t$ of $w_t \in \langle a,b \rangle$.  There exist distinct elements $h_t, k_t$ in the subgroup $U_s = \langle g_i \mid i \in J_s \rangle \leq G_s$ such that in $G_s$ we have
\begin{equation*}
 \bar w_t^{-1}h_t \bar w_t=k_t  .
\end{equation*}
\end{enumerate}

Furthermore, to each triple of partial transformations $(\rho_{s}, \tau_s , \sigma_s)$ we assign a positive integer $D_s \in \N$, defined recursively as $D_0 =1$ and
\[ D_s = \operatorname{lcm}(D_{s-1},  2r_s M_s )  ,\]
where $r_s$ is the integer appearing in \ref{cond:edgewords} and $M_s$ is the one appearing in \ref{cond: integer-M}. Note that, whenever $1 \leq t \leq s$,  the integer $D_{t}$ divides $D_s$, and that $2r_tM_t$ divides $D_s$. This integer will be of use in the proof of Lemma~\ref{prop:collapse}.

We enumerate some straightforward consequences of the conditions above. On the one hand, \ref{cond:nesting} and~\ref{cond:backforth} imply that
\[ \rho=\bigcup_{s\ge0}\rho_s,\qquad
 \tau=\bigcup_{s\ge0}\tau_s,\qquad
 \sigma=\bigcup_{s\ge0}\sigma_s
\]
are well-defined permutations of $\mathbb Z$ that fix $0$. On the other hand, \ref{cond:purity}, yields that the subgroups
\[U=\bigcup_{s\ge0}U_s \quad \hbox{and} \quad V=\bigcup_{s\ge0}V_s\]
are pure in $A$ and $B$, respectively. Indeed, if a positive power of an element of $A$ belongs to $U$, it already belongs to some finitely generated subgroup $U_s$, so the element itself belongs to $U_s$ and thus to $U$. (The same argument applies to $V$.)

We also observe a couple of straightforward consequences of Conditions~\ref{cond: integer-M} and~\ref{cond:abwords}.\footnote{The integers $M_t$ and the elements $k_t$ and $h_t$ are chosen when the corresponding requirement is first met and are not changed subsequently. Previously established identities remain true in $G_s$ for any $s \geq t$, and thus in the final group $G$, as a consequence of the amalgamation relations being already prescribed.}

\begin{lemma}
Let $\pi \colon G_s \rightarrow Q$ be a group homomorphism such that $\pi(u_t) =1$ for $1 \leq t \leq s$. Then
\[\pi(a^{2 r_t M_t})=\pi(b^{2 r_t M_t}) .\] 
\end{lemma}

\begin{lemma}
Let $\pi \colon G_s \rightarrow Q$ be a group homomorphism such that $\pi(w_t)=1$ for $1 \leq t \leq s$. Then
\[\pi(h_t k_t^{-1})= 1 .\]  
\end{lemma}

\subsection{Extension algorithm}\label{sec:41}
Once again, suppose that we are equipped with a starting triple $(\rho_{s-1},   \tau_{s-1},  \sigma_{s-1})$ of injective partial transformations of $\Z$ fixing $0$. Our current aim is to describe the mechanisms by which the triple of partial transformations $(\rho_{s},  \tau_{s},  \sigma_{s})$ is obtained, drawing on Camm’s original construction and adapting it to ensure the purity of $U$ and $V$ in their respective vertex groups.
Our algorithm consists of three preparatory steps that extend the domains and images of $\rho_{s-1}$, $\tau_{s-1}$ and $\sigma_{s-1}$ to ensure that every map in our genuine extension procedure makes sense. Then, the remainder of the algorithm consists in applying four independent types of extensions which will be used in Section~\ref{sec:simplicity}.

\subsubsection{Preliminary steps} We explain the three preliminary steps in the following constructions, so that we are able to refer to them in Section~\ref{sec:42}.

\begin{construction}\label{con:1st}
    The first  preliminary step is to guarantee that
    \[z_s \in \dom(\rho_{s-1})\cap \im(\rho_{s-1}) \cap \dom(\tau_{s-1})\cap \im(\tau_{s-1}) \cap \dom(\sigma_{s-1})\cap \im(\sigma_{s-1})  .\]
    If this condition is already met, we directly proceed to Construction~\ref{con:2nd}. Otherwise, we proceed as follows. Since $\tau$ does not require any purity assumption, if $z_s \notin \dom(\tau_{s-1})$ or $z_s \notin \im(\tau_{s-1})$, we extend $\tau_{s-1}$ arbitrarily so that $z_s$ is both in the domain and the image of $\tau_s$. If $z_s \notin \Dom(\rho_{s-1})$ or $z_s \notin \Dom)(\sigma_{s-1})$, by Lemma~\ref{lem:private}, we can arbitrarily add a point to their domains while preserving injectivity and purity, as its putative image has only to avoid a finite set. If $z_s \notin \im(\sigma_{s-1})$ or $z_s \notin \im(\rho_{s-1})$, we can apply the same reasoning to the inverse partial injection.\footnote{The automorphism $\alpha \in \operatorname{Aut}(F(a, p))$ defined on the generators by $\alpha(a)=p^{-1}$, $\alpha(p)=a^{-1}$ maps $H(\theta)$ isomorphically to $H(\theta^{-1})$, because
    \[\alpha \left(a^ip^{\theta(i)}\right) =p^{-i}a^{-\theta(i)} =\left(a^{\theta(i)}p^i\right)^{-1}  .\]}
\end{construction}
    
\begin{construction}\label{con:2nd}
   The second preliminary step ensures that the word $u_s$ is realised in $U_s$. We write
    \[ u_s = g_{i_1}^{\varepsilon_1} \dots g_{i_r}^{\varepsilon_r}  ,\]
    with $\varepsilon_k\in\{\pm 1\}$, in reduced form. For each distinct index $i_k$ occurring in $u_s$, we complete the values of $\rho_{s}(i_k)$, $\tau_{s}(i_k)$ and $\sigma_{s}\tau_{s}(i_k)$ in that order, keeping intact every value already defined in the original stage. If $\rho_{s-1}$ is undefined at $i_k$, we can assign its image using Lemma~\ref{lem:private}. If $\tau_{s-1}$ is undefined at $i_k$, we choose an arbitrary integer
    \[ t \not\in \im(\tau_{s-1}) \cup \Dom(\sigma_{s-1}) ,\]
    and we set $\tau_{s}(i_k) = t$. (Since $t \notin \im(\tau_{s-1})$, then the extended $\tau_{s}$ remains injective, while as $t \notin \dom(\sigma_{s-1})$, then $t$ is available as a new domain point of $\sigma_{s}$). Finally, if necessary, we apply Lemma~\ref{lem:private} at the domain point $\tau_{s}(i_k)$ for the extended $\sigma_{s}$. Consequently, after this construction is implemented, every index $i_k$ occurring in $u_s$ will belong to the final set $J_{s}$.
\end{construction}

\begin{construction}\label{con:3rd} The third and last preliminary step involves integers that will subsequently be used to carry out the extension of Type~\textup{IV} described below. Let $\bar w_s$ be a cyclically reduced conjugate of $w_s$. If $\bar w_s$ is a power of $a$ or $b$, we omit this step. Otherwise, without loss of generality, we write
\[ \bar w_s = a^{m_1}b^{n_1}\cdots a^{m_\ell}b^{n_\ell}  , \]
with nonzero exponents $m_j$, $n_j$. We choose $2\ell +1$ integers
\[ x_1, \dots, x_{\ell+1}, y_1, \dots, y_\ell \]
such that $x_\gamma$ and $x_\gamma-m_\gamma$, with the latter taken only for $\gamma\leq\ell$, are pairwise distinct and lie outside $\Dom(\rho_{s-1})$, and that, likewise, $y_\gamma$ and $y_\gamma-n_\gamma$ are pairwise distinct and lie outside $\Dom(\sigma_{s-1})$. These conditions exclude only finitely many integers. We define their images with successive applications of Lemma~\ref{lem:private}.
\end{construction}

In order to proceed with the succeeding extension steps of the algorithm, we retain the notation $\rho_{s-1}$, $\tau_{s-1}$ and $\sigma_{s-1}$, assuming that these transformations have already been extended according to Constructions~\ref{con:1st}, \ref{con:2nd} and~\ref{con:3rd}. In particular, we assume that $J_{s-1}$ contains all the additional integers introduced in these constructions, which are crucial for the next extensions to be well-defined. 

Let $N_s$ and $M_s$ be two integers such that 
\[
N_s > \max_{\theta \in \{ \rho_{s-1},  \tau_{s-1}, \sigma_{s-1} \}}\left\{|j|,| \theta(j)| \mid
j\in\operatorname{Dom}(\theta)\right\},
\]
and $M_s>4N_s$. Assuming~\ref{cond:backforth}, $N_s \geq |s/2|$, and therefore $M_s \geq |2s|$. Accordingly, the sequence of integers $M_s$ appearing in~\ref{cond: integer-M} is unbounded. Using these integers, we now introduce the four extension mechanisms that will ultimately ensure that conditions \ref{cond:nesting}–\ref{cond:abwords} are satisfied.

\subsubsection{Type \textup{I}} This is the analogue of Camm's Condition~(III).  We define
\begin{gather*}
     \rho_s(M_s)=M_s,\quad
     \rho_s(M_s+1)=M_s+1,\\
     \tau_s(M_s)=M_s,\quad
     \tau_s(M_s+1)=M_s+2, \\
      \sigma_s(M_s)=M_s,\quad
     \sigma_s(M_s+2)=M_s+3  .
\end{gather*}
The Type~\textup{I} extensions supply the amalgamated product with the relations
\[ a^{M_s}p^{M_s}=b^{M_s}q^{M_s},\qquad a^{M_s+1}p^{M_s+1}=b^{M_s+2}q^{M_s+3}  .\]

Moreover, the extensions of $\rho_{s-1}$ and $\sigma_{s-1}$ are particular instances of Lemma~\ref{lem:cascade}, as $\rho_{s-1}(1)=1$ and $\sigma_{s-1}(2)=3$ in view of \eqref{eq:seed}. Indeed, write $S^{\rho_{s-1}}=\{0,1\}$ and $S^{\sigma_{s-1}}=\{0,2\}$. In each case, the lemma applies with  $N=N_s$, $M=M_s$, and the auxiliary maps defined as $\pi_i= \operatorname{id}_{\{0, 1\}}$ if $i \in S^{\theta}$, and $\pi_i = \operatorname{id}_{\{0 \}}$ if $i \in \dom(\theta) \setminus S^\theta$, where $\theta\in\{\rho_{s-1},\sigma_{s-1}\}$.

\subsubsection{Type \textup{II}} This is the analogue of Camm's Condition~(IV).  For every $i \in J_{s-1}$, we define
\begin{gather*}
    \rho_s(3M_s)=3M_s,\quad
    \rho_s(3M_s+i)=3M_s+\rho_{s-1}(i),\\
      \tau_s(3M_s)= 3M_s,\qquad
    \tau_s(3M_s+i)=3M_s+\tau_{s-1}(i)  , \\
    \sigma_s(3M_s)=3M_s, \quad
    \sigma_s(3M_s+\tau_{s-1}(i))=3M_s+\sigma_{s-1}\tau_{s-1}(i)  .
\end{gather*}
For each existing relation $a^ip^{\rho_{s-1}(i)} = b^{\tau_{s-1}(i)}q^{\sigma_{s-1}\tau_{s-1}(i)}$, we therefore obtain the translated relation
\[ a^{3M_s+i}p^{3M_s+\rho_{s}(i)} = b^{3M_s+\tau_{s}(i)} q^{3M_s+\sigma_{s}\tau_{s}(i)} . \]

These extensions for $\rho_{s-1}$ and $\sigma_{s-1}$ are also particular cases of Lemma~\ref{lem:cascade} with parameters $N =N_s$ and $M=M_s$. The auxiliary maps are $\pi_i=\operatorname{id}_{\{0,3\}}$ with $i\in J_{s-1}$, for $\rho_{s-1}$; and with $i\in \tau_{s-1}(J_{s-1})$, for $\sigma_{s-1}$. Outside of these integers, all the remaining auxiliary maps are $\pi_i=\operatorname{id}_{\{0\}}$.

\subsubsection{Type \textup{III}}
This is the analogue of Camm's Condition~ (V). Let
\[ u_s  =
 g_{i_1}^{\varepsilon_1} \cdots g_{i_r}^{\varepsilon_r}  ,
\]
be a reduced word with indices $i_k \in J_{s-1} \setminus\{0\}$ and exponents $\varepsilon_k \in \{\pm1\}$. For every nonnegative integer $k \leq r$, we define $L_k= 2k+5$ and
\[ \rho_s(L_k M_s) = \sigma_s(L_k M_s) = \tau_s(L_k M_s) = L_k M_s . \]
If $\varepsilon_k=1$, we define 
\begin{align*}
    \rho_s(L_{k-1} M_s +i_k)
    &=L_k M_s + \rho_{s-1}(i_k),\\
    \tau_s(L_{k-1} M_s + i_k)
    &=L_{k-1} M_s + \tau_{s-1}(i_k),\\
    \sigma_s(L_{k-1}M_s+\tau_{s-1}(i_k))
    &= L_k M_s+\sigma_{s-1}\tau_{s-1}(i_k)  .
\end{align*}
Meanwhile, if $\varepsilon_k=-1$, we define
\begin{align*}
    \rho_s(L_k M_s + i_k)
    &=L_{k-1} M_s+\rho_{s-1}(i_k),\\
    \tau_s(L_k M_s+i_k)
    &=L_kM_s+\tau_{s-1}(i_k),\\
    \sigma_s(L_kM_s + \tau_{s-1}(i_k))
    &=L_{k-1}M_s+\sigma_{s-1}\tau_{s-1}(i_k)  .
\end{align*}

For $\rho_s$ and $\sigma_s$, these extensions are again particular applications of Lemma~\ref{lem:cascade}. Indeed, for the sake of a slimmer notation, we set
\[ (Y_k,Z_k)=
\begin{cases}
(L_{k-1},L_k),&\varepsilon_k=1 ,\\
(L_k,L_{k-1}),&\varepsilon_k=-1 .
\end{cases}
\]

For the partial transformation $\rho_{s-1}$, we define the partial transformations by the images
\[ \pi_0(0)=0, \quad \pi_0(L_k)=L_k, \quad \pi_{i_k}(0)=0 \quad \hbox{and} \quad \pi_{i_k}(Y_k)=Z_k . \]
For the rest of points $i \in \dom(\rho_{s-1})$, we set $\pi_i= \operatorname{id}_{\{0\}}$. 

Likewise, for $\sigma_{s-1}$, for every $i \in \dom(\sigma_{s-1})$, we set the images
\[ \pi_0(0)=0, \quad \pi_0(L_k)=L_k, \quad \pi_{\tau(i_k)}(0)=0 \quad \hbox{and} \quad \pi_{\tau(i_k)}(Y_k)=Z_k , \]
and $\pi_i= \operatorname{id}_{\{0\}}$ for the remaining $i \in \dom(\rho_{s-1})$.

Since the intervals $[L_{k-1},L_k]$ intersect only at consecutive endpoints, the maps $\pi_i$ are partial injections unless two consecutive assignments have the same domain point or the same image. This only happens if either $g_i^{-1}g_i$ or $g_ig_i^{-1}$ appears in the expression of $u_s$, which is impossible, as we have written $u_s$ with a reduced expression. The same reasoning, together with Lemma~\ref{lem:separation-scales}, ensures that the extended partial transformation $\tau_s$ remains injective.

We extract the algebraic computation that underlies~\ref{cond: integer-M}.

\begin{lemma}
\label{lem:condition C5 is true}
Let $X_k=a^{-L_kM_s}b^{L_kM_s} \in \langle a,b \rangle$. An extension of Type~\textup{III} provides the identity
\[
\left(g_{i_k}^{\varepsilon_k}\right)^{-1}
 X_{k-1}
 g_{i_k}^{\varepsilon_k} = X_k  .
\]
\end{lemma}
\begin{proof}
Assume first that $\varepsilon_k=1$.
Since $a^{i_k}p^{\rho_{s-1}(i_k)} = b^{\tau_{s-1}(i_k)}q^{\sigma_{s-1}\tau_{s-1}(i_k)}$, then 
\[
 a^{L_{k-1}M_s+i_k}p^{L_k M_s+\rho_{s-1}(i_k)}
 =
 b^{L_{k-1}M_s+\tau_{s-1}(i_k)}
 q^{L_k M_s+\sigma_{s-1}\tau_{s-1}(i_k)}, \]
and hence
\[ 
 a^{-(L_{k-1}M_s+i_k)} b^{L_{k-1}M_s+\tau_{s-1}(i_k)} =
 p^{L_k M_s+\rho_{s-1}(i_k)}
 q^{-(L_k M_s+\sigma_{s-1}\tau_{s-1}(i_k))}  . \]
Therefore,
\begin{align*}
 g_{i_k}^{-1}X_{k-1}g_{i_k}
 &=
 p^{-\rho_{s-1}(i_k)}
 a^{-i_k}
 a^{-L_{k-1}M_s}b^{L_{k-1}M_s}
 b^{\tau_{s-1}(i_k)}
 q^{\sigma_{s-1}\tau_{s-1}(i_k)}
\\
 &=
 p^{-\rho_{s-1}(i_k)}
 \left(
  a^{-(L_{k-1}M_s+i_k)}
  b^{L_{k-1}M_s+\tau_{s-1}(i_k)}
 \right)
 q^{\sigma_{s-1}\tau_{s-1}(i_k)}
\\
 &=
 p^{-\rho_{s-1}(i_k)}
 p^{L_k M_s+\rho_{s-1}(i_k)}
 q^{-(L_kM_s+\sigma_{s-1}\tau_{s-1}(i_k))}
 q^{\sigma_{s-1}\tau_{s-1}(i_k)}
\\
 &=
 p^{L_k M_s}q^{-L_k M_s}.
\end{align*}
Finally, $a^{L_k M_s}p^{L_k M_s} = b^{L_k M_s}q^{L_k M_s}$ yields
\[ p^{L_k M_s}q^{-L_k M_s} =
 a^{-L_k M_s}b^{L_k M_s} = X_k  . \]

If $\varepsilon_k=-1$, a similar computation gives the result. 
\end{proof}

\subsubsection{Type \textup{IV}}
This is the analogue of Camm's Condition~(VI). Let $\bar w_s \in \langle a,b \rangle$ be the cyclically reduced conjugate of $w_s$. Suppose that $\bar w_s$ is not a power of $a$ or $b$, and that 
\begin{equation*} 
\bar w_s=a^{m_1}b^{n_1}\dots a^{m_\ell}b^{n_\ell}  ,
\end{equation*}
for some $m_j \neq0$ and  $n_j \neq0$. Let $x_1,\ldots,x_{\ell+1}, y_1,\ldots,y_\ell$ be the integers chosen in Construction~\ref{con:3rd}.

Furthermore, for the same  length $r=r_s$ as in Type~\textup{III} and indexes $1\leq\gamma\leq\ell+1$, we set
\[ C_\gamma = 2(r + \ell-\gamma) +9
\quad \hbox{and} \quad
D_\gamma = C_\gamma-1  \]
so that
\[ C_1 > D_1 > C_2 > D_2 > \dots > C_{\ell+1} > D_{\ell+1} > 2r + 5 .\footnote{We stress that $L_r = 2r+5$, and thus this bound ensures that we do not have any overlap between Type~\textup{IV} and the previous types.} \]
We extend $\rho_{s-1}$ by assigning, for $1\leq\gamma\leq\ell+1$,
\begin{align*}
    \rho_s(C_\gamma M_s + x_\gamma)
    &= C_\gamma M_s + \rho_{s-1}(x_\gamma) ,\\
    \rho_s(D_\gamma M_s + x_\gamma)
    &= D_\gamma M_s + \rho_{s-1}(x_\gamma) ,
\end{align*}
and, for $1\leq\gamma\leq\ell$,
\begin{align*}
    \rho_s(C_\gamma M_s + x_\gamma-m_\gamma)
    &= C_\gamma M_s + \rho_{s-1}(x_\gamma-m_\gamma) ,\\
    \rho_s(D_\gamma M_s + x_\gamma-m_\gamma)
    &= D_\gamma M_s + \rho_{s-1}(x_\gamma-m_\gamma)  .
\end{align*}
Likewise, for $1\leq\gamma\leq\ell$, the partial transformation $\tau_{s-1}$ is extended by
\begin{align*}
    \tau_s(C_1M_s+x_1)&=C_1M_S ,\\
    \tau_s(D_1M_s+x_1)&=D_1M_S ,\\
    \tau_s(C_\gamma M_s + x_\gamma-m_\gamma)
    &= C_\gamma M_s + y_\gamma ,\\
    \tau_s(D_\gamma M_s + x_\gamma-m_\gamma)
    &= D_\gamma M_s + y_\gamma ,\\
    \tau_s(C_{\gamma+1} M_s + x_{\gamma+1})
    &= C_\gamma M_s + y_\gamma-n_\gamma ,\\
    \tau_s(D_{\gamma+1} M_s + x_{\gamma+1})
    &= D_\gamma M_s + y_\gamma-n_\gamma .
\end{align*}

Finally, for $\sigma_{s-1}$, we assign  for $1\leq\gamma\leq\ell$,
\begin{align*}
    \sigma_s(C_1M_s)&=C_1M_s ,\\
    \sigma_s(D_1M_s)&=D_1M_S ,\\
    \sigma_s(C_\gamma M_s + y_\gamma)
    &= C_\gamma M_s + \sigma_{s-1}(y_\gamma) ,\\
    \sigma_s(D_\gamma M_s + y_\gamma)
    &= D_\gamma M_s + \sigma_{s-1}(y_\gamma) ,\\
    \sigma_s(C_\gamma M_s+y_\gamma-n_\gamma)
    &= C_\gamma M_s + \sigma_{s-1}(y_\gamma-n_\gamma) ,\\
    \sigma_s(D_\gamma M_s+y_\gamma-n_\gamma)
    &= D_\gamma M_s + \sigma_{s-1}(y_\gamma-n_\gamma) .
\end{align*}

Note that, by Lemma~\ref{lem:separation-scales} and the choice of the integers in Construction~\ref{con:3rd}, all the new domain points are pairwise distinct, as are their images. Hence, all these extensions are injective.

For both $\rho_{s-1}$ and $\sigma_{s-1}$, these extensions are also an instance of Lemma~\ref{lem:cascade}. For $\rho_{s-1}$, $\gamma \in \{ 1, \dots, \ell+1\}$ and $j \in \{1, \dots, \ell\}$, we consider the auxiliary partial transformations
\[ \pi_{x_\gamma}=\operatorname{id}_{\{0,C_\gamma,D_\gamma\}}
\quad \hbox{and} \quad
\pi_{x_j-m_j}=\operatorname{id}_{\{0,C_j,D_j\}} .
\]
Meanwhile, for $\sigma_{s-1}$ and $j \in \{1, \dots, \ell\}$, we use
\[\pi_0=\operatorname{id}_{\{0,C_1,D_1\}}
\quad \hbox{and} \quad
\pi_{y_j}=\pi_{y_j-n_j}=\operatorname{id}_{\{0,C_j,D_j\}} .\]
In both cases, all remaining auxiliary maps are
$\pi_i=\operatorname{id}_{\{0\}}$.

We conclude with a computation needed to prove Condition~\ref{cond:abwords}.

\begin{lemma}
\label{lem:condition C6 is true}
For every $\gamma \in \{1, \dots, \ell+1\}$, let
$E_{\gamma-1} = g_{C_\gamma M_s+x_\gamma}
g_{D_\gamma M_s+x_\gamma}^{-1}$. For every $1\leq\gamma\leq\ell$, an extension of Type~\textup{IV} provides the identities
\[ b^{-n_\gamma}a^{-m_\gamma} E_{\gamma-1} a^{m_\gamma}b^{n_\gamma} = E_\gamma . \]
\end{lemma}

\begin{proof}
A direct calculation, using $C_\gamma-D_\gamma=1$, gives
\begin{align*}
 g_{C_\gamma M_s+x_\gamma}
 g_{D_\gamma M_s+x_\gamma}^{-1}
 &=
 a^{C_\gamma M_s+x_\gamma}
 p^{C_\gamma M_s+\rho_{s-1}(x_\gamma)}
 p^{-(D_\gamma M_s+\rho_{s-1}(x_\gamma))}
 a^{-(D_\gamma M_s+x_\gamma)}
\\
 &=
 a^{C_\gamma M_s+x_\gamma}
 p^{M_s}
 a^{-(D_\gamma M_s+x_\gamma)} .
\end{align*}
Hence,
\[
 a^{-m_\gamma}E_{\gamma-1}a^{m_\gamma} =
 g_{C_\gamma M_s+x_\gamma-m_\gamma}
 g_{D_\gamma M_s+x_\gamma-m_\gamma}^{-1}  .
\]
Since $g_i=h_{\tau_s(i)}$,
\[
 a^{-m_\gamma}E_{\gamma-1}a^{m_\gamma} =
 h_{C_\gamma M_s+y_\gamma}
 h_{D_\gamma M_s+y_\gamma}^{-1} .
\]
Similarly,
\[
 b^{-n_\gamma}
 h_{C_\gamma M_s+y_\gamma}
 h_{D_\gamma M_s+y_\gamma}^{-1}
 b^{n_\gamma} =
 h_{C_\gamma M_s+y_\gamma-n_\gamma}
 h_{D_\gamma M_s+y_\gamma-n_\gamma}^{-1}  .
\]
Finally, since $\tau_{s}$ underwent an extension of Type~\textup{IV}, the right hand side of the formula above is
\[
 g_{C_{\gamma+1}M_s+x_{\gamma+1}}
 g_{D_{\gamma+1}M_s+x_{\gamma+1}}^{-1}
 =
 E_\gamma  .
\]
Therefore,
\[
 b^{-n_\gamma}a^{-m_\gamma}
 E_{\gamma-1}
 a^{m_\gamma}b^{n_\gamma}
 =
 E_\gamma,
\]
as required.
\end{proof}

\subsubsection{An example}
\label{example}
We conclude Section~\ref{sec:41} showcasing the first two steps of our algorithm.
\begin{example}
We start with the triple $(\rho_0,  \tau_0,  \sigma_0)$ of partial injections in Equation~\eqref{eq:seed}. We have $z_1=1$, and suppose that we set $u_1=ap$ and $w_1=ab$.
Constructions~\ref{con:1st} and~\ref{con:2nd} require no new assignments, as $1$ is in both the domain and the image of $\theta_0$ for any $\theta \in \{\rho, \tau, \sigma\}$.  For Construction~\ref{con:3rd}, we choose $x_1=y_1=6$
and $x_2=7$, and set
\begin{align*}
    \rho_1(5)&=11, & \rho_1(6)&=23, & \rho_1(7)&=47,\\
    \sigma_1(5)&=15, & \sigma_1(6)&=31.
\end{align*}
We now take $N_1=48$ and $M_1=200$. Observe that $r_1=1$ as $u_1 = g_1$, and that $L_0 =5$ and $L_1=7$. 
Writing $(i,j)$ for the assignment $i\mapsto j$,
the four types of extensions yield the following new assignments:
\begin{align*}
\text{Type~\textup{I}:}\quad
&\rho_1: (200,200), \; (201,201),\\
&\tau_1: (200,200), \; (201,202),\\
&\sigma_1: (200,200), \; (202,203).\\
\text{Type~\textup{II}:}\quad
&\rho_1: (600,600), \; (601,601), \; (602,602), \; (603,603), (604,605),\\
&\tau_1: (600,600), \; (601,601), \; (602,602), \; (603,604), \; (604,603),\\
&\sigma_1: (600,600), \; (601,601), \; (602,603), \; (603,605), \; (604,607).\\
\text{Type~\textup{III}:}\quad
&\rho_1,  \sigma_1: (1000,1000), \; (1001,1401), \;  (1400,1400),\\
&\tau_1: (1000,1000), \; (1001,1001),  \; (1400,1400).\\
\text{Type~\textup{IV}:}\quad
&\rho_1: (1607,1647), \; (1807,1847),  \; (2005,2011),\\
&\phantom{\rho_1:} (2006,2023), \; (2205,2211), \; (2206,2223),\\
&\tau_1: (1607,2005), \; (1807,2205), \; (2005,2006),\\
&\phantom{\tau_1:} \; (2006,2000),  \; (2205,2206), \; (2206,2200), \\
&\sigma_1: (2000,2000), \; (2005,2015), \; (2006,2031),\\
&\phantom{\sigma_1:} \; (2200,2200), \; (2205,2215), \; (2206,2231).\\
\end{align*}

We now move to stage $2$ with $z_2=-1$, and we suppose that
$u_2=g_5^{-1}$ and $w_2=a$.
Since $-1$ belongs neither to the domain nor to the
image of any of the three transformations,
Construction~\ref{con:1st} is required.
We set
\[
    \tau_1(-1)=-1,\qquad
    \rho_1(-1)=\sigma_1(-1)=4500,
\]
and then, applying the same procedure to the inverse maps,
\[
    \rho_1(4500)=\sigma_1(4500)=-1  .
\]
In Construction~\ref{con:2nd}, since $\rho_1(5)=11$
but $\tau_1(5)$ is undefined, we set
\[
    \tau_1(5)=7,\qquad \sigma_1(7)=-4600 .
\]
Construction~\ref{con:3rd} and Type~\textup{IV} are omitted since $w_2=a$ is a power of $a$. We take $N_2=4601$ and $M_2=20000$, and obtain
the following assignments of Type~\textup{I}:
\begin{align*}
    &\rho_2 \colon (20000,20000), \;(20001,20001),\\
    &\tau_2 \colon (20000,20000), \;(20001,20002), \\
      &\sigma_2 \colon (20000,20000), \;(20002,20003)  .
\end{align*}
The extension of Type~\textup{II} consists of translating by
$60000$ the initial assignments and all
assignments of the first stage, together with
\begin{align*}
    &\rho_2 \colon (59999,64500), \;(60005,60011),\\
    &\tau_2 \colon (59999,59999),  \;(60005,60007), \\
      &\sigma_2 \colon (59999,64500), \;(60007,55400) .
\end{align*}
Finally, the extension of Type~\textup{III} adds the assignments
$(100000,100000)$ and $(140000,140000)$ to all three
transformations, together with
\begin{align*}
    &\rho_2 \colon (140005, 100011),\\
    &\tau_2 \colon (140005,140007), \\
      &\sigma_2 \colon (140007,95400)  .
\end{align*}
\end{example}

\subsection{Induction}\label{sec:42}
We now prove that Conditions~\ref{cond:nesting}--\ref{cond:abwords} are preserved by our algorithm.

\begin{lemma}\label{thm:finite-extension}
Let $s \geq 1$, and let $(\rho_{s-1},\sigma_{s-1},\tau_{s-1})$ be a triple of finite partial injections of $\mathbb Z$ fixing $0$, with the initial values of~\eqref{eq:seed} and satisfying~\ref{cond:nesting}--\ref{cond:abwords} at stage $s-1$. Then there exists a triple $(\rho_s,\sigma_s,\tau_s)$ of partial injections of $\Z$ satisfying~\ref{cond:nesting}--\ref{cond:abwords} at stage $s$. 
\end{lemma}

\begin{proof}
We apply the algorithm described in Section~\ref{sec:41} to obtain the triple $(\rho_s,\sigma_s,\tau_s)$.

We start with the consequences of the preliminary steps. First, Construction~\ref{con:1st} yields that $z_s$ is in the domain and in the image of all three maps. Furthermore, for every $k < s$, we already have that  $z_k \in \Dom(\theta) \cap \im(\theta)$, for all $\theta \in \{\rho_{s-1}, \sigma_{s-1}, \tau_{s-1}\}$. Hence, \ref{cond:backforth} is satisfied. Second, we observe that~\ref{cond:edgewords} is a straightforward consequence of Construction~\ref{con:2nd}.

Once the three preliminaries step have been performed, we can set $N =N_s$ and $M=M_s$ as in Section~\ref{sec:41}, and we apply the Extensions of Type \textup{I}--\textup{IV} in turn. Observe that for Types \textup{I}--\textup{IV}, every new domain or image point is of the form $cM+j$ with $|j|<N$. Since $cM+j=c'M+j'$, Lemma~\ref{lem:separation-scales} yields that $c=c'$ and $j=j'$. Thus, by the way we have chosen the points in Construction~\ref{con:3rd}, all the points added to the domains and the images are distinct, and the maps are well-defined partial injections.

We now keep track of the veracity of the properties~\ref{cond:nesting}--\ref{cond:abwords}. Note that \ref{cond:nesting} is clear, because the extensions leave all previous assignments unaltered. In particular, $0$ is fixed. For~\ref{cond:purity}, it suffices to observe that
all new assignments are made either in accordance with Lemma~\ref{lem:private} or by means of extensions of Types~\textup{I}--\textup{IV}, which, observed while introducing them, are particular instances of Lemma~\ref{lem:cascade}. We are left with verifying~\ref{cond: integer-M} and~\ref{cond:abwords}.

We start with the former. Applying Lemma~\ref{lem:condition C5 is true} successively to all the generators $g_i$ appearing in the reduced form of $u_s$, we obtain $u_s^{-1}X_0 u_s =X_r$. Since $X_0=a^{-5M}b^{5M}$ and $X_r=a^{-(5+2r)M}b^{(5+2r)M}$,
\[ u_s^{-1}a^{-5M}b^{5M}u_s = a^{-(5+2r)M}b^{(5+2r)M}  . \]
In particular, \ref{cond: integer-M} is satisfied.

We now deal with the last condition.
Suppose that the cyclically reduced word $\bar w_s$ involves both generators. By Lemma~\ref{lem:condition C6 is true} applied in succession for every $1 \le \gamma \le \ell$, we obtain
\[\bar w_s^{-1}E_0\bar w_s =
 b^{-n_\ell}a^{-m_\ell}
 \cdots
 b^{-n_1}a^{-m_1}
 E_0
 a^{m_1}b^{n_1}
 \cdots
 a^{m_\ell}b^{n_\ell}
 =
 E_\ell  .\]
By the assignments of Type~\textup{IV}, both $E_0$ and $E_\ell$ belong to $\langle g_i\mid i\in J_s\rangle$. Moreover,
\[
    E_0E_\ell^{-1}
    =g_{C_1M_s+x_1}g_{D_1M_s+x_1}^{-1}
     g_{D_{\ell+1}M_s+x_{\ell+1}}
     g_{C_{\ell+1}M_s+x_{\ell+1}}^{-1}
\]
is a nontrivial reduced word in the free generators of $U_s$, as the four indices are distinct. Thus, setting $h_s=E_0$ and $k_s=E_\ell$ establishes
Condition~\ref{cond:abwords} for $\bar w_s$.
Moreover, all identities required for the preceding words $w_t$, for $1\le t < s$, remain valid, because $(\rho_{s-1},\sigma_{s-1},\tau_{s-1})$ enjoys~\ref{cond:abwords}. Indeed, by~\ref{cond:nesting}, $(\rho_s,\sigma_s,\tau_s)$ extends $(\rho_{s-1},\sigma_{s-1},\tau_{s-1})$, and $J_t \subseteq J_s$, the corresponding elements $h_t$ and $k_t$ can be realised in $G_s$, and they remain distinct. Hence,~\ref{cond:abwords} holds for $(\rho_s,\sigma_s,\tau_s)$.

Therefore, the triple $(\rho_s,\sigma_s,\tau_s)$ built via the algorithm detailed in Section~\ref{sec:41} enjoys the required properties, and the proof is complete.
\end{proof}

\subsection{Nonisomorphic groups}\label{sec:43}

Recall that when choosing the value $t$ for $\tau(i_k)$ in the extension procedure, we only required that 
\[ t \notin \im(\tau_{s-1}) \cup \Dom(\sigma_{s-1})  ,\]
because the purity requirements in~\ref{cond:purity} concern only the transformations $\rho$ and $\sigma$. At each step $s$, the excluded set is finite, and Lemma~\ref{lem:private} supplies an adequate extension of $\sigma_{s-1}$ regardless of the choice of $t$.  We may therefore construct uncountably many compatible triples $(\rho,\sigma,\tau)$ starting from the initial partial transformations $(\rho_0, \sigma_0, \tau_0)$ defined in~\eqref{eq:seed}.

More precisely, let $\alpha \in \{0 , 1 \}^{\N}$ be a binary sequence. We associate the initial triple $(\rho_0,  \tau_0,  \sigma_0)$ to the empty sequence. Suppose by induction that for $\alpha \in \{0, 1\}^\N$ of length $s$, {\it i.e.} $\alpha(i)=0$ whenever $i > s$, there exists a triple of partial transformations $(\rho_\alpha,\tau_\alpha, \sigma_\alpha)$ that satisfies Conditions~\ref{cond:nesting}--\ref{cond:abwords} at stage $s$. Following Construction \ref{con:2nd}, whenever $i \in J_{s+1}$ and\footnote{At those stages at which no such index arises naturally, 
we tacitly enlarge the sequence so as to get 
one. This entails no change in the subsequent argument.}
\[ i  \notin\Dom (\rho_\alpha) \cup \Dom(\tau_\alpha) , \]
we use Lemma~\ref{lem:private} to assign an admissible value $\rho_\alpha(i)$. Subsequently, we choose two distinct integers
\[ t_{\alpha,0},  t_{\alpha,1} \notin \im(\tau_\alpha) \cup \Dom(\sigma_\alpha) .\]
For each $\beta \in \{0,1\}$, we set $\tau_\alpha(i)=t_{\alpha,\beta}$, and then extend $\sigma_\alpha$ at $t_{\alpha,\beta}$ using again Lemma~\ref{lem:private}. Finally, we complete the remaining steps of the algorithmic construction described in Section~\ref{sec:41}. In view of Lemma~\ref{thm:finite-extension}, the resulting two possible successor triples  
$(\rho_{\alpha\beta},\sigma_{\alpha\beta},\tau_{\alpha\beta})$,  where $\beta \in \{0,1\}$, satisfy ~\ref{cond:nesting}--\ref{cond:abwords} at $s+1$. Moreover,  \[
\rho_{\alpha 0}(i_\alpha)
= \rho_{\alpha 1}(i_\alpha), 
\qquad \text{whereas} \qquad
\tau_{\alpha 0}(i_\alpha) \neq \tau_{\alpha 1}(i_\alpha) .
\]

Therefore, with this inductive procedure, for every sequence $\eta \in \{0, 1 \}^{\N}$, we obtain a triple of partial injective transformations $(\rho_\eta, \sigma_\eta, \tau_\eta)$. Indeed, we set
\[
\rho_\eta = \bigcup_{s\geq 0}\rho_{\eta|_s} , \qquad
\sigma_\eta = \bigcup_{s\geq 0}\sigma_{\eta|_s} , \qquad
\tau_\eta = \bigcup_{s\geq 0}\tau_{\eta|_s}  ,
\]
where $\eta|_{s}$ refers to the tuple consisting of the first $s$ entries of $\eta$ and zeros elsewhere. Note that two of them coincide if and only if they are associated with the same $\eta$. 

We set 
\[ G_\eta = A \ast_\phi B = \langle a,  p,  b,  q \mid a^i p^{\rho_\eta(i)}= b^{\tau_\eta(i)}q^{\sigma_\eta(\tau_\eta(i))}, \forall i \in \Z \rangle ,\]
the amalgamated product corresponding to the triple $(\rho_\eta, \sigma_\eta, \tau_\eta)$.

\begin{proposition}\label{prop:continuum}
The family
\[ \left\{ G_\eta \mid \eta \in \{0, 1 \}^\N \right\} \]
consists of uncountably many nonisomorphic groups. 
\end{proposition}
\begin{proof}
Let $F_4$ be the free group of rank $4$, and for each tuple $\eta \in \{0, 1\}^\N$, let $N_\eta$ be the kernel of the natural epimorphism $F_4 \rightarrow G_\eta$. The veracity of the statement relies on the fact that all these kernels are distinct.

Let $\eta_1, \eta_2 \in \{0,1\}^\N$ be two distinct sequences. At their first differing entry, there is an integer $i$ such that
\[ \rho_{\eta_1}(i)=\rho_{\eta_2}(i)=r,
\quad \text{and} \quad
\tau_{\eta_1}(i)=t_1\neq t_2=\tau_{\eta_2}(i) . \]
We set $s_1=\sigma_{\eta_1}(t_1)$ and
$s_2=\sigma_{\eta_2}(t_2)$, and we consider the word 
\[ w=a^i p^r q^{-s_1}b^{-t_1}\in N_{\eta_1} . \]
The image of $w$ in $G_{\eta_2}$ via the natural epimorphism is
\[ b^{t_2}q^{s_2-s_1}b^{-t_1} ,\]
which is nontrivial, because in $b$ it has a nonzero total exponent $t_2 - t_1$, and $F(b, q)$ embeds into $G_{\eta_2}$. In particular, all these kernels are distinct.

We fix a group $G_\eta$ isomorphic to the quotients $F_4/N_\eta$. Observe that $G_\eta$ is countable, and hence there are at most countably many epimorphisms $F_4 \rightarrow G_\eta$, each determined by the images of the four free generators. Thus, every given isomorphism type occurs with at most countably many distinct kernels. Therefore, our uncountably many pairwise distinct kernels yield uncountably many isomorphism classes, as required.
\end{proof}


\section{Simplicity}\label{sec:simplicity}
In this section, we prove that the amalgamated products constructed in \cref{sec:recursion} are simple. The strategy we follow is essentially the one introduced by Camm, but we follow the exposition in \cite[Section~3]{CasalsGarretaKazachkovNuez}.

We start by establishing the rank-two analogue of \cite[Lemma 3.4]{CasalsGarretaKazachkovNuez}.

\begin{lemma}\label{lem:camm-transversals}
\phantom{.}

\begin{enumerate}[$(a)$]
    \item The sets $\{a^n \mid n\in \Z\}$ and $\{b^n \mid n\in \Z\}$ are right transversals for $U$ in $A$ and $V$ in $B$, respectively.
    \item The elements $a$ and $b$ generate a free group of rank $2$, and the intersection $\langle a,b\rangle \cap U$ is trivial.
    \item Every element $g \in G$ has a unique expression $g = uv$ where $u \in U$ and $v \in \langle a, b \rangle$.
\end{enumerate}
\end{lemma}
\begin{proof}
We preliminary prove that 
\[ U \cap \langle a \rangle = U \cap \langle p \rangle = \{ 1 \}  .\]
Indeed, an element of $U$ is a freely reduced product of the symbols $g_i^{\pm1} = \left(a^ip^{\rho(i)} \right)^{\pm 1}$. At boundaries, the only possible cancellations merge to expressions like 
\[
 p^{\rho(i)}p^{-\rho(j)}
     =p^{\rho(i)-\rho(j)}
 \quad\text{or}\quad
 a^{-i}a^j=a^{j-i}  .
\]
Their exponents are nonzero, as otherwise $i=j$ (recall that $\rho$ is injective) and the original product would not be reduced.  Therefore, the reduced expression of any nontrivial element of $U$ contains both generators, which proves our claim.

We turn our attention to $(a)$ for $U$ in $A$. The case for $V$ in $B$ is identical. First, for every word $h \in A$, we prove that $U h = U a^n$ for some $n \in \Z$. We proceed by induction on the length of $h$ (with respect to the canonical generators $a$ and $p$). The base case is clear, as $U \cdot 1 = U\cdot  a ^{0}$. We write $h= \tilde{h} x^\varepsilon$, where $x \in \{ a, p \}$ and $\varepsilon \in \{\pm 1 \}$. Assume, by induction hypothesis, that  $U \tilde{h} =U a^n$ for some $n \in \Z$. Since $g_n=a^n p^{\rho(n)}$, then $Ua^n=Up^{-\rho(n)}$. Hence, if $x =a$, 
\[ Uh=U\tilde{h} a^\varepsilon = Ua^na^\varepsilon =Ua^{n+\varepsilon} , \]
while, if $x=p$, 
\[ Uh = U\tilde{h} p^\varepsilon =  Ua^np^\varepsilon = Up^{-\rho(n)+\varepsilon} = Ua^{\rho^{-1}(\rho(n)-\varepsilon)}  . \] 

Moreover, all these cosets are distinct. Indeed, if $U a^n = U a^m$, then 
$$a^{n-m} \in U \cap \langle a \rangle = \{ 1 \}   . $$

Point $(b)$ follows from the normal form of elements in amalgamated products. Indeed, any word $w(a,b) \in \langle a, b \rangle$ corresponds to a nontrivial element not in $U$. Therefore, $a$ and $b$ do freely generate $\langle a, b \rangle$ and
\[\langle a, b \rangle \cap U = \{1\} .\]

Finally, we focus on $(c)$. 
By $(a)$ and by the normal form of elements in amalgamated products, every $g\in G$ admits an expression $g = u w$ with $u \in U$ and $w \in \langle a, b \rangle$. Furthermore, by $(b)$, this expression is unique. Indeed, if $uw=u'w'$, then 
\[w(w')^{-1}=u^{-1}u'\in \langle a, b \rangle \cap U=\{1\}  .  \qedhere\]
\end{proof}

\begin{lemma}\label{prop:collapse}

For every nontrivial $u \in U$, the normal closure $\langle u \rangle^G$ is equal to $G$.
\end{lemma}
\begin{proof}
We aim to prove that the quotient $G/ \langle u \rangle^G$ is trivial. Let $s$ be a positive integer such that, according to ordering of $\mathbb{Z}$ chosen in~\ref{cond:edgewords}, $u=u_s$, and put $r = r_s$ and $M=M_s$. 
Since $G$ satisfies~\ref{cond: integer-M}, we have the following identity in $G$:
\[ u^{-1}a^{-5M}b^{5M}u =a^{-(5+2r)M}b^{(5+2r)M} . \]
By factoring by $\langle u \rangle^G$, we obtain 
\[
 a^{-5M}b^{5M} =a^{-(5+2r)M}b^{(5+2r)M} \pmod{\langle u \rangle^G}  ,
\]
which yields $\langle u \rangle^G a^{2rM} =\langle u \rangle^G b^{2rM}$.
We set $T= M_{s+1}$. Since $2rM $ divides $T$, raising the last equality to the power $T/(2rM)$ yields $\langle u \rangle^G a^{T} = \langle u \rangle^G b^{T}$. Moreover, since the maps underwent an extension of Type~\textup{I}, we have that
\[ a^Tp^T = b^Tq^T \quad \hbox{and} \quad a^{T+1}p^{T+1} = b^{T+2}q^{T+3}  . \]
From the first equality, $\langle u \rangle^G p^T = \langle u \rangle^G q^T$. From the second relation, 
\[ a^T(ap)p^T=b^T(b^2q^3)q^T  ,\]
which implies $\langle u \rangle^G ap = \langle u \rangle^G b^2 q^3$.
Recall the relations in Equation~\eqref{eq:relations}:
\[ap=bq, \quad  a^2p^2 = b^2q^3, \quad a^4p^5=b^3q^5  . \]
We get
\[ \langle u \rangle^G a^2p^2 = \langle u \rangle^G b^2 q^3 = \langle u \rangle^G ap ,\] thus $\langle u \rangle^G ap = \langle u \rangle^G$ and $\langle u \rangle^G a = \langle u \rangle^G p^{-1}$. Furthermore,
\[ \langle u \rangle^G bq = \langle u \rangle^G b^2q^3 = \langle u \rangle^G \]
implies $\langle u \rangle^G b = \langle u \rangle^G q = \langle u \rangle^G$. Finally, 
\[ \langle u \rangle^G a = \langle u \rangle^G a^5 a^{-4} = \langle u \rangle^G p^{-5} a^{-4} = \langle u \rangle^G q^{-5}b^{-3} = \langle u \rangle^G  .\]
Therefore, $\langle u \rangle^G a = \langle u \rangle^G p = \langle u \rangle^G$. As all four generators vanish in the quotient, $\langle u \rangle^G = G$.
\end{proof}

\begin{lemma}\label{lem:camm-ab-edge}

Let $N \unlhd G$ be a normal subgroup of $G$. Suppose that $N\cap  \langle a , b \rangle$ is nontrivial. Then  $N\cap U$ is nontrivial.
\end{lemma}
\begin{proof}
Let $w \in N\cap \langle a , b \rangle$ be a nontrivial element. Recall that $w =w_s$ for some integer $s$, according to the ordering used for~\ref{cond:abwords}. Note that, since $N$ is normal in $G$, any $\langle a, b \rangle$-conjugate of $w$ also belongs to $N \cap \langle a , b \rangle$, and hence we can assume that 
\[w = \overline w_s  , \] 
where $\overline w_s$ is the cyclically reduced conjugate referred to in~\ref{cond:abwords}.
Using that $N$ is normal, if $w =a^m$ (or $w = b^n$), then $a^{-m} b^{-1} a^m b$ (or $a^{-1}b^{-n} a b^n$) is in $N \cap \langle a,b \rangle$. Thus, we might assume without lossing generality that $w$ contains both generators $a$ and $b$ in its cyclically reduced form. According to \cref{lem:condition C6 is true}, there exist distinct elements $h, k \in U$ such that 
\[ w^{-1}h w = k  . \]
In particular, $hN= kN$, and thus $h^{-1}k$ is a nontrivial element belonging to $N \cap U$. 
\end{proof}

\begin{lemma}\label{lem:camm-diagonal-centralizer}

For every positive integer $\ell$, and for every element $u\in U$, there exists an integer $t > \ell$ such that the element $a^{-t} b^t$ commutes with $u$.
\end{lemma}
\begin{proof}
Let $u=u_s$ for a positive integer $s$ corresponding to the arbitrary ordering introduced in Condition~\ref{cond:edgewords}, and let $J_s \subseteq\mathbb Z\setminus\{0\}$ be the finite set  defined in~\eqref{eq:Js}, so that
\[ u\in\langle g_i = a^i p^{\rho(i)} \mid i\in J_s \rangle .\]
We set, for any $j \geq s$, $t = 3 M_j$. Since the transformations were built via an extension of Type~\textup{II}, we have the relations
\[
 a^tp^t=b^tq^t \quad \hbox{and} \quad a^tg_ip^t=b^tg_iq^t . 
\]
Hence, for every $i \in J_j$, we compute
\[ (a^{-t}b^t) g_i = g_i (p^tq^{-t}) = g_i (a^{-t}b^t) . \]
In particular, $a^{-t}b^t$ commutes with all the elements $g_i$ for which $i \in J_j$. Therefore, since $J_s \subseteq J_j$, $a^{-t}b^t$ does also commute with $u$. Finally, since the indices $M_s$ tend to infinity as $s$ increases, we can choose $t > \ell$. 
\end{proof}

\begin{proposition}\label{prop:simple}
The amalgamated product $A \ast_\phi B$ is simple.
\end{proposition}
\begin{proof}
Let $N$ be a nontrivial normal subgroup of $G$,  and let $g\in N$ be any nontrivial element. We aim to prove that $N \cap U$ is nontrivial, because, if so, then $N=G$ in view of Lemma~\ref{prop:collapse}.

According to \cref{lem:camm-transversals}~$(c)$, we can uniquely write $g = uw$ with $u \in U$ and $w \in \langle a, b \rangle$. If $w=1$, then $g = u \in N \cap U$, and thus $N \cap U$ is nontrivial.
Hence, we must assume that $w$ is nontrivial. Let $\ell$ be its length with respect to the generators $\{a,  b\}$. By Lemma~\ref{lem:camm-diagonal-centralizer}, there is an integer $t > \ell$ such that $a^{-t}b^t$ commutes with $u$. We define the element
\[ \eta = [ g , a^{-t} b^t ]. \]
As $N$ is normal, $\eta \in N$, and, since $a^{-t}b^t$ and $u$ commute,
\[ \eta = [ uw , a^{-t} b^t ] = [ w , a^{-t}b^t ] \in \langle a , b \rangle  . \]
Observe that, as $a^{-t}b^t$ is not a proper power in $\gen{a,b}$,
\[ \mathbf{C}_{\gen{a,b}}(a^{-t}b^t) = \gen{a^{-t}b^t} .\]
Since the length of $w$ is $\ell$, and $t > \ell$, it follows that
\[ w \notin \mathbf{C}_{\gen{a,b}}(a^{-t}b^t) .\]

Therefore, $\eta$ is nontrivial.
In particular, $N \cap \gen{a,b}$ is nontrivial. Hence, \cref{lem:camm-ab-edge} implies that $N \cap U$ is nontrivial, and the proof is completed by using \cref{prop:collapse}.
\end{proof}


\section{\texorpdfstring{$3/2$}{32}-generation}\label{sec:witness}
In this section we prove that for every triple of permutations satisfying the prescribed Conditions \ref{cond:nesting}--\ref{cond:abwords}, Camm's amalgamated products are not $3/2$-generated, providing us with the last ingredient in the proof of Theorem~\ref{thm:main}.

For this purpose, we consider the standard Bass-Serre tree $\Ta$ of the amalgamated product $G = A \ast_\phi B$ (see, for instance, \cite{DicksDunwoodyGroups,SerreTrees}). Recall that the vertices of this graph are the disjoint union of the sets of right cosets of $A$ and $B$
$$\textsf{V} \Ta = G \backslash A \cup G \backslash B  ,$$
whereas the edges are the right cosets of the amalgamated subgroup $U$ 
$$ \textsf{E} \Ta = G \backslash U  .$$
Two vertices $Ag$ and $Bg$ are adjacent through the edge $Ug$. Note also that $G$ acts on $\Ta$ by right multiplication. In particular, the stabiliser of a vertex $Ag$ is $A^g$, of  a vertex $Bg$ is $B^g$, and of an edge $Ug$ is $U^g = A^g \cap B^g$. The \emph{translation length} of an automorphism $g \in G$ is defined by 
\[ \mathbf{L}(g) = \min_{ \ve  \in \mathsf{V} \Ta} \operatorname{dist} (\ve,  \ve g)  , \]
where $\operatorname{dist}$ denotes the usual distance in a graph. An element $g \in G$ is \emph{elliptic} if it fixes a vertex of $\textsf{V}\Ta$, or, equivalently, if $\mathbf{L}(g)=0$. In contrast, an element $g\in G$ with positive translation length is said to be \emph{hyperbolic}.

We observe that the purity of $U$ in $A$ and of $V$ in $B$ yields the purity of every edge-stabiliser in the vertex-stabiliser of the adjacent vertices. For a vertex $\ve \in \mathsf{V}\Ta$ and for an edge $\mathsf{e} \in \mathsf{E}\Ta$, we denote by $G_\ve$ and $G_\mathsf{e}$ the stabiliser of $\ve$ and $\mathsf{e}$, respectively. For the remainder of the section, we denote by $\ve_0$ the vertex corresponding to the vertex group $A$.

\begin{lemma}\label{lem:stabilize}
Let $\ve \in \textsf{V} \Ta$ be a vertex, and let $\mathsf{e} \in \mathsf{E}\Ta$ be an edge incident to $\ve$.
Then $G_\mathsf{e}$ is pure in $G_\ve$.

\end{lemma}
\begin{proof}
As the argument is identical using the purity of $V$ in $B$, we may assume that $\ve = \ve_0 g$ and $\mathsf{e} = Ug$. Let $x \in G_\ve$ be an element such that $x^ n\in G_\mathsf{e}$ for some nonzero integer $n$. By the structure of the stabilisers, $x = y^g $ for some $y \in A$. Hence, 
\[ \left( y^n \right)^g  =  \left( y^g \right)^n = x^n  \in G_\mathsf{e}= U^g   , \]
and thus $y^n \in U$. By the purity of $U$ in $A$, $y \in U$ and $x \in U^g = G_\mathsf{e}$.
This completes the proof.
\end{proof}

\begin{lemma}\label{cor:Apure}

The amalgamated factors $A$ and $B$ are pure in $G$. 
\end{lemma}

\begin{proof}
Let $x \in G$ be an element such that $x^n\in A$ for some nonzero integer $n$. As $x^n$ fixes $\ve_0$, $x^n$ is elliptic. Moreover, the equality
\[ \mathbf{L}(x^n) = |n|  \mathbf{L}(x) \]
yields that $x$ is also elliptic. Let $\ve_k \in \textsf{V} \Ta$ be fixed by $x$, and let
\[ \ve_0 \xleftarrow{\;\mathsf{e}_1\;} \ve_1 \xleftarrow{\;\mathsf{e}_2\;} \dots \xleftarrow{\;\mathsf{e}_k\;}  \ve_k \]
be the geodesic path that goes from $\ve_k$ to $\ve_0$ in $\Ta$. As $x^n$ fixes both endpoints, it must fix the entire path. In particular, $x^n \in G_{\mathsf{e}_i} $ for every $i\in \{1, \dots, k\}$.

We claim that $x$ fixes every vertex $\ve_i$ lying on the segment. By Lemma~\ref{lem:stabilize}, $x \in G_{\mathsf{e}_k}$, and, as $G_{\mathsf{e}_k} \le G_{\mathsf{v}_{k-1}}$, $x \in G_{\mathsf{v}_{k-1}}$. By finitely iterating the same reasoning, we prove the claim. Therefore, $\ve_0$ is fixed by $x$, and hence $x \in G_{\ve_0} = A$. This is precisely the fact that $A$ is pure in $G$.

A \emph{verbatim} proof can be repeated to show the result for $B$.
\end{proof}

We determine the vertices fixed by nontrivial powers of $a$, which will ultimately be the element belonging to no generating pair. For any element $g \in G$, we define
\[ \Ta^{g} = \bigcup_{n\ne 0}   \mathrm{Fix}(g^n) = \left\{ \ve \in \textsf{V}\Ta \mid g^n \in G_\ve \text{ for some } n \neq 0 \right\}  .\]

\begin{lemma}\label{prop:a2}
The unique vertex fixed by an arbitrary nonzero power of $a$ is $\ve_0=A$, that is,
\[ \Ta^{a} = \{\ve_0\} .\]
\end{lemma}
\begin{proof}
Recall that the edges incident to $A$ are the cosets $Ug$ with $g \in A$. By Lemma~\ref{lem:camm-transversals}~$(a)$, these edges are precisely $Ua^n$ for $n \in \Z$. In particular, as
\[ (Ua^n) \cdot a^m = Ua^{n + m} , \]
it follows that every nonzero power $a^m$ does not fix any edge incident with $\ve_0$. In particular, $a^m$ cannot fix any vertex $\ve_k$ distinct from $\ve_0$, because otherwise $\mathsf{e}_0$, the edge incident with $\ve_0$ belonging to the geodesic path connecting $\ve_0$ and $\ve_k$, would be fixed.
\end{proof}

We use two mechanisms to exclude the fact that $a$ belongs to a generating pair, depending on whether the other putative generator is elliptic or hyperbolic. For that purpose, we use two results of Kapovich and
Weidmann, which we state in the form needed in this manuscript.

\begin{lemma}[\cite{KapovichWeidmann1999}, Lemma~2.1]\label{lem:KW21}
    Let $g,s \in G$ be two elliptic elements such that $\Ta^g$ and $\Ta^s$ are disjoint. Then there exists an edge $\mathsf{e} \in \mathsf{E}\Ta$ such that $\gen{g,s}_\mathsf{e}$ is trivial.
    
\end{lemma}
\begin{lemma}[\cite{KapovichWeidmann1999}, Lemma~2.2]\label{lem:KW22}
    Let $g,s \in G$ be two elements such that $g$ is elliptic and $s$ is hyperbolic. Suppose that $\mathbf{L}(s)$ is minimal among all the translation lengths of the elements $g^isg^j$, for some integers $i,j$, and that $\Ta^g$ and $\Ta^gs$ are disjoint. Then there exists an edge $\mathsf{e} \in \mathsf{E}\Ta$ such that $\gen{g,s}_\mathsf{e}$ is trivial.
\end{lemma}

\begin{proposition}\label{prop:no-mate}
For every $h\in G$, the subgroup $\langle a, h\rangle$ is proper in $G$. In particular, $G$ is not $3/2$-generated.
\end{proposition}

\begin{proof}
Aiming for a contradiction, suppose that $\langle a, h\rangle = G$ for some $h \in G$.  Let $s \in G$ be an element such that $\mathbf{L}(s)$ is minimal among all the elements of the form $a^iha^j$ with $i, j \in \Z$.
Observe that $\langle a, s \rangle = \langle a, h \rangle$, and hence we can focus on $s$. In particular, $s$ cannot be an element of $A$, because otherwise $\langle a, s \rangle \leq A$. We distinguish two cases, according to $s$ being elliptic or not.

Assume that $s$ is hyperbolic. By Lemmas~\ref{prop:a2} and~\ref{lem:KW22}, since $s \notin A$, there exists an edge $\mathsf{e}$ whose stabiliser in $\langle a,s\rangle$ is trivial. However, as $\langle a,s\rangle=G$, such a stabiliser is a conjugate of the nontrivial subgroup $U$. This is a contradiction.

Assume now that $s$ is elliptic. We claim that $\mathcal T^a$ and $\mathcal T^s$ are disjoint. Assume they are not. By Lemma~\ref{prop:a2}, there exists a nonzero integer $k$ such that $\ve_0s^k=\ve_0$, that is, $s^k \in A$. By Lemma~\ref{cor:Apure}, $A$ is a pure subgroup of $G$, and thus $s \in A$.  This contradiction proves the claim. Hence, we have established that $a$ and $s$ satisfy the hypotheses of \cref{lem:KW21}. From here, we can reach a contradiction in the same way as we did for the hyperbolic case.

Since all cases lead to a contradiction, we proved that $a$ does not belong to any generating pair, as desired.
\end{proof}

We conclude with the proof of the main theorem, which is now straightforward.
\begin{proof}[Proof of Theorem~\ref{thm:main}]
In view of Proposition~\ref{prop:continuum}, \cref{sec:recursion} produces uncountably many triples of permutations defining pairwise nonisomorphic amalgamated products $G=A*_\phi B$, which are infinite and such that $U$ and $V$ are pure in their respective vertex groups. These groups are $2$-generated by \cref{prop:two-generation}, simple by \cref{prop:simple}, and not $3/2$-generated by \cref{prop:no-mate}.
\end{proof}


\bibliographystyle{plain}
\bibliography{biblio.bib}

\begin{thebibliography}{10}

\bibitem{automata}
J.-C. Birget, S.~Margolis, J.~Meakin, and P.~Weil.
\newblock {{\texttt{PSPACE}}}-complete problems for subgroups of free groups and inverse finite automata.
\newblock {\em Theor. Comput. Sci.}, 242:247--281, 2000.

\bibitem{BDHH}
C.~Bleak, C.~Donoven, S.~Harper, and J.~Hyde.
\newblock Generating simple vigorous groups.
\newblock Preprint, {\tt arXiv:2607.21754}, 2026.

\bibitem{Thompson}
C.~Bleak, S.~Harper, and R.~Skipper.
\newblock Thompson's group {$T$} is {$3/2$}-generated.
\newblock {\em Isr. J. Math.}, 274(1):1--20, 2026.

\bibitem{Bois1}
J.-M. Bois.
\newblock Generators of simple {Lie} algebras in arbitrary characteristics.
\newblock {\em Math. Z.}, 262:715--741, 2009.

\bibitem{Bois2}
J.-M. Bois.
\newblock Generators of simple {Lie} algebras. {II}.
\newblock {\em Forum Math.}, 22:525--538, 2010.

\bibitem{BreuerGuralnickKantor2008}
T.~Breuer, R.~M. Guralnick, and W.~M. Kantor.
\newblock Probabilistic generation of finite simple groups, {II}.
\newblock {\em J. Algebra}, 320(2):443--494, 2008.

\bibitem{BurnessGuralnickHarper2021}
T.~C. Burness, R.~M. Guralnick, and S.~Harper.
\newblock The spread of a finite group.
\newblock {\em Annals of Math.}, 193(2):619--687, 2021.

\bibitem{Camm1953}
R.~Camm.
\newblock Simple free products.
\newblock {\em J. Lond. Math. Soc.}, 28:66--76, 1953.

\bibitem{CJZ25}
O.~Cantor, U.~Jezernik, and A.~Zozaya.
\newblock Two-generation of traceless matrices over finite fields.
\newblock {\em Linear Algebra Appl.}, 713:1--17, 2025.

\bibitem{CasalsGarretaKazachkovNuez}
M.~Casals-Ruiz, A.~Garreta, I.~Kazachkov, and J.~de~la Nuez~Gonz{\'a}lez.
\newblock Simple groups with infinite verbal width and the same positive theory as free groups.
\newblock {\em Isr. J. Math.}, 254:39--56, 2023.

\bibitem{Cox}
C.~G. Cox.
\newblock On the spread of infinite groups.
\newblock {\em Proc. Edinb. Math. Soc., II. Ser.}, 65:214--228, 2022.

\bibitem{DelgadoVentura}
J.~Delgado and E.~Ventura.
\newblock Stallings' automata.
\newblock In {\em Languages and automata. GAGTA book 3}, pages 95--159. Berlin: De Gruyter, 2024.

\bibitem{DicksDunwoodyGroups}
W.~Dicks and M.~J. Dunwoody.
\newblock {\em Groups Acting on Graphs}, volume~17 of {\em Cambridge Studies in Advanced Mathematics}.
\newblock Cambridge University Press, Cambridge, 1989.

\bibitem{DonovenHarper2020}
C.~Donoven and S.~Harper.
\newblock Infinite $3/2$-generated groups.
\newblock {\em Bull. Lond. Math. Soc.}, 52:657--673, 2020.

\bibitem{EgriNagyMitchellNehaniv}
A.~Egri-Nagy, J.~D. Mitchell, and C.~L. Nehaniv.
\newblock {SgpDec}: Cascade (de)compositions of finite transformation semigroups and permutation groups.
\newblock In H.~Hong and C.~Yap, editors, {\em Mathematical Software---ICMS 2014}, volume 8592 of {\em Lecture Notes in Computer Science}, pages 75--82. Springer, 2014.

\bibitem{Polak23}
G.~Golan-Polak.
\newblock Thompson's group {$F$} is almost {$3/2$}-generated.
\newblock {\em Bull. Lond. Math. Soc.}, 55(5):2144--2157, 2023.

\bibitem{Guba1986}
V.~S. Guba.
\newblock A finitely generated simple group with free {$2$}-generated subgroups.
\newblock {\em Siberian Math. J.}, 27(5):670--684, 1986.

\bibitem{GuralnickKantor2000}
R.~M. Guralnick and W.~M. Kantor.
\newblock Probabilistic generation of finite simple groups.
\newblock {\em J. Algebra}, 234(2):743--792, 2000.

\bibitem{HarperSurvey}
S.~Harper.
\newblock The spread of finite and infinite groups.
\newblock In C.~M. Campbell, M.~R. Quick, E.~F. Robertson, C.~M. Roney-Dougal, and D.~I. Stewart, editors, {\em Groups St Andrews 2022 in Newcastle}, volume 496 of {\em London Mathematical Society Lecture Note Series}, pages 74--117. Cambridge University Press, 2024.

\bibitem{KapovichWeidmann1999}
I.~Kapovich and R.~Weidmann.
\newblock Two-generated groups acting on trees.
\newblock {\em Arch. Math.}, 73:172--181, 1999.

\bibitem{Laffey}
T.~J. Laffey.
\newblock Simultaneous reduction of sets of matrices under similarity.
\newblock {\em Linear Algebra Appl.}, 84:123--138, 1986.

\bibitem{Ore}
M.~W. Liebeck, E.~A. O'Brien, A.~Shalev, and P.~H. Tiep.
\newblock The {Ore} conjecture.
\newblock {\em J. Eur. Math. Soc. (JEMS)}, 12:939--1008, 2010.

\bibitem{SerreTrees}
J.-P. Serre.
\newblock {\em Trees}.
\newblock Springer, Berlin-Heidelberg, 1980.
\newblock Original French edition published by the Société Mathématique de France in 1977.

\bibitem{Stein}
A.~Stein.
\newblock {{\(1\tfrac 12\)}}-generation of finite simple groups.
\newblock {\em Beitr. Algebra Geom.}, 39:349--358, 1998.

\end{thebibliography}

\end{document}